\documentclass[preprint,12pt]{elsarticle}

\usepackage[margin=1in]{geometry}
\usepackage[T1]{fontenc}
\usepackage[utf8]{inputenc}
\usepackage{lmodern}
\usepackage{microtype}
\usepackage{amsmath,amssymb,amsthm,mathtools}
\usepackage{enumitem}
\usepackage{longtable}
\usepackage{array}
\usepackage{listings}
\usepackage[hidelinks]{hyperref}
\usepackage[nameinlink,noabbrev]{cleveref}

\newcommand{\R}{\mathbb{R}}
\newcommand{\C}{\mathbb{C}}
\newcommand{\F}{\mathbb{F}}
\newcommand{\Z}{\mathbb{Z}}
\newcommand{\A}{\mathcal{A}}
\newcommand{\B}{\mathcal{B}}
\newcommand{\T}{\mathbb{T}}
\newcommand{\HH}{\mathbb{H}}
\newcommand{\OO}{\mathbb{O}}

\DeclareMathOperator{\Aut}{Aut}

\DeclareMathOperator{\Span}{span}

\theoremstyle{plain}
\newtheorem{theorem}{Theorem}[section]
\newtheorem{proposition}[theorem]{Proposition}
\newtheorem{lemma}[theorem]{Lemma}
\newtheorem{corollary}[theorem]{Corollary}

\theoremstyle{definition}
\newtheorem{definition}[theorem]{Definition}
\newtheorem{convention}[theorem]{Convention}

\theoremstyle{remark}
\newtheorem{remark}[theorem]{Remark}

\makeatletter
\let\ps@pprintTitle\ps@plain
\makeatother

\begin{document}

\begin{frontmatter}

\title{Classification of Sign-Twisted Graded Real Division Algebras}

\author[unalm]{Luis A. Wills-Toro}
\author[unalm]{Juan D. V\'elez}
\address[unalm]{Universidad Nacional de Colombia}

\begin{abstract}
We complete the classification, up to graded algebra isomorphism, of
finite-dimensional real division algebras with a homogeneous basis
\(\{v_g:g\in G\}\) satisfying \(v_gv_h=C(g,h)v_{gh}\), where
\(G\) is a finite group and \(C(g,h)\in\{\pm1\}\).  No associativity
or associator symmetry is assumed.  The dimension theorem reduces the
problem to groups of orders \(1,2,4,8\).  Combining the earlier abelian
classification with the results proved here gives exactly fifteen
graded-isomorphism classes: the real, complex, quaternion, tesseranion,
and octonion algebras, four classes graded by \(\Z_4\times\Z_2\), and
six classes graded by \(Q_8\).  No division algebra in this class is
graded by \(D_4\) or \(\Z_8\).

The principal new obstruction settles the unrestricted cyclic case.
A balanced-cycle criterion for semilinear signed permutations, combined
with homogeneous principal isotopy, reduces every hypothetical
\(\Z_8\)-graded example to two normal forms with six essential signs.
Eight universal determinant identities exclude both forms without
enumerating their sign parameters.  For \(Q_8\), exact determinant
and orbit verifications classify a seven-sign family into six
graded-isomorphism classes.  We also give finite linear obstructions
for elementary abelian groups of rank at least four and for \(D_4\).
All computations use exact arithmetic.  The classification extends
precisely to real scalar tables whose positive part is a homogeneous
coboundary; arbitrary real scalar tables lie outside this assertion.
\end{abstract}


\end{frontmatter}

\section{Introduction}

Let \(G\) be a finite group with identity element \(e\).  A \emph{normalized
real scalar table} on \(G\) is a map
\[
  C:G\times G\longrightarrow \R^*,
  \qquad
  C(e,g)=C(g,e)=1.
\]
It defines a real algebra
\[
  \R_CG=\bigoplus_{g\in G}\R v_g,
  \qquad
  v_av_b=C(a,b)v_{ab}.
\]
No associativity assumption is imposed.  A \emph{sign table} is the special
case in which \(C(a,b)\in\{\pm1\}\) for all \(a,b\).

The classification is taken up to graded algebra isomorphism.  Thus two
normalized scalar tables \(C\) on \(G\) and \(C'\) on \(G'\) define the same
graded object if there exist a group isomorphism
\[
  \varphi:G\longrightarrow G'
\]
and scalars \(\lambda_g\in\R^*\), with \(\lambda_e=1\), such that
\[
  v_g\longmapsto \lambda_g v'_{\varphi(g)}
\]
extends to an algebra isomorphism.  Equivalently,
\[
  C'(\varphi(a),\varphi(b))
  =
  C(a,b)\frac{\lambda_{ab}}{\lambda_a\lambda_b}
  \qquad(a,b\in G).
\]
Hence homogeneous rescaling of basis vectors and automorphic relabelling of the
grading group do not change the classification problem.  In the sign-valued
case, homogeneous sign rescaling amounts to multiplying the table by a sign
coboundary.

The passage from real scalar tables to sign tables is not automatic in the
nonassociative setting: positive magnitudes need not be removable by homogeneous
rescaling.  We therefore isolate the exact hypothesis needed for that reduction.
A scalar table is called \emph{sign-reducible} if its positive part is a
homogeneous coboundary.  The sign-reduction lemma,
\cref{lem:sign-reduction}, proves that every sign-reducible scalar table is
graded-isomorphic to its sign table.  This is the precise sense in which the
classification may be reduced to \(\{\pm1\}\)-valued structure constants.  No
such reduction is asserted for arbitrary real scalar tables.

We say that \(\R_CG\) has the \emph{division property} if
\[
  xy\neq0
  \qquad(0\neq x,y\in\R_CG).
\]
Since the algebra is finite-dimensional, this is equivalent to invertibility of
left and right multiplication by every nonzero element.  Throughout the paper,
the phrase \emph{real division algebra} is used in this finite-dimensional
nonassociative sense: every nonzero left and right multiplication map is
bijective, equivalently the algebra has no zero divisors.  For general
background on nonassociative algebras we refer to Schafer \cite{Schafer}.

The first restriction is dimensional.  By the theorem of Hopf, Kervaire, Bott
and Milnor, a finite-dimensional real division algebra has dimension only
\[
  1,\ 2,\ 4,\ 8;
\]
see \cite{Hopf,Kervaire,BottMilnor}.  Since
\[
  \dim_\R\R_CG=|G|,
\]
only groups of orders \(1,2,4,8\) can occur in the present framework.  The
orders \(1\) and \(2\) give \(\R\) and \(\C\).  In order \(4\), one obtains the
quaternion algebra \(\HH\), graded by \((\Z_2)^2\), and the tesseranion algebra
\(\T\), graded by \(\Z_4\).  The first genuinely delicate range is order \(8\),
where the groups are
\[
  \Z_8,\qquad
  \Z_4\times\Z_2,\qquad
  (\Z_2)^3,\qquad
  D_4,\qquad
  Q_8.
\]

The aim of this paper is to complete this classification for every
finite grading group.  Wills--Toro \cite{DivAlgI} treated the abelian
groups other than \(\Z_8\), obtaining the classical algebras, the
tesseranion, and four algebras graded by \(\Z_4\times\Z_2\).
We recall the latter four tables in \cref{prop:bison-classification},
so that the complete list is explicit in the present article.
Our contributions are the unrestricted cyclic obstruction, the
dihedral obstruction, the six-class \(Q_8\) classification, and a
finite-linear treatment of elementary abelian groups.  The completeness
statement combines these results with the cited abelian classification.

The cyclic obstruction has a structural proof.  Two-support tests first
give an affine family of sign exponents.  Three-support pencils then
act on complex coordinate lines by linear or conjugate-linear maps.
Nonsingularity forces a balance condition on every semilinear cycle.
Homogeneous principal isotopes and automorphic relabelling reduce the
resulting possibilities to two normal forms.  Eight determinant
identities, uniform in the remaining signs, yield contradictions in
both forms.  Isotopy is used here only to preserve the division
property in a nonexistence proof; all classification counts continue
to use graded algebra isomorphism.

Three elementary principles organize the arguments.
\begin{enumerate}[label=\textup{(\arabic*)}]
  \item \textbf{Coboundary reduction.}  Homogeneous rescaling replaces \(C\) by
  a coboundary-equivalent scalar table and preserves the zero-divisor property.

  \item \textbf{Subgroup forcing.}  If \(H\leq G\) and \(\R_CG\) has no zero
  divisors, then the subgroup algebra \(\R_{C|_H}H\) also has no zero divisors.
  Thus order-two subgroups force complex signs, and cyclic order-four subgroups
  force tesseranion blocks.

  \item \textbf{Low-support determinant tests.}  Instead of expanding full
  degree-eight determinants at once, one first tests multiplication by elements
  supported on two or three homogeneous basis vectors.  These tests often
  produce decisive finite sign systems.
\end{enumerate}

An auxiliary argument in Section 6 treats the cyclic case under the
symmetry \(r(x,y,z)=r(y,x,z)\), where
\[
 r(x,y,z)=\frac{C(y,z)C(x,yz)}{C(x,y)C(xy,z)}.
\]
It illustrates the role of associators, but the complete theorem below
and its proof in Section 9 require no such symmetry.

\begin{theorem}[Complete graded classification]
\label{thm:main-classification}
Let \(G\) be a finite group and let
\(C:G\times G\to\{\pm1\}\) be a normalized sign table.  Then
\(\R_CG\) is a division algebra if and only if it is graded-isomorphic,
allowing an isomorphism of grading groups, to exactly one of the
following fifteen graded algebras:
\begin{enumerate}[label=\textup{(\roman*)}]
 \item \(\R\) over \(\{e\}\), and \(\C\) over \(\Z_2\);
 \item \(\HH\) over \((\Z_2)^2\), and \(\T\) over \(\Z_4\);
 \item \(\OO\) over \((\Z_2)^3\);
 \item the four algebras \(\B_1,\B_2,\B_3,\B_4\) over
 \(\Z_4\times\Z_2\), recalled in \cref{prop:bison-classification};
 \item the six \(Q_8\)-graded classes
 \(\mathbf{x},\mathbf{b},\mathbf{d},\mathbf{p},\mathbf{q},\mathbf{w}\)
 of \cref{thm:Q8-graded-isomorphism-classification}.
\end{enumerate}
In particular, the only possible grading groups are
\[
 \{e\},\quad \Z_2,\quad (\Z_2)^2,\quad \Z_4,\quad
 (\Z_2)^3,\quad \Z_4\times\Z_2,\quad Q_8.
\]
There are no examples over \(D_4\) or \(\Z_8\), and none over any
group of order outside \(\{1,2,4,8\}\).  The same classification holds
for sign-reducible real scalar tables, after homogeneous rescaling.
\end{theorem}

\begin{proof}
The real division-algebra dimension theorem restricts \(|G|\) to
\(1,2,4,8\).  The order-one and order-two cases are immediate from
the division property.  Section 4 treats the order-four blocks and
recalls the four \(\Z_4\times\Z_2\) classes from \cite{DivAlgI}.
The elementary abelian cases follow from
\cref{cor:elementary-abelian-classification}.  Sections 7 and 8 exclude
\(D_4\) and give the six \(Q_8\) classes, respectively.
\Cref{thm:Z8-unrestricted} excludes \(\Z_8\).  These exhaust the
groups of the permitted orders.  The cited results establish existence
and uniqueness within each listed grading group; different groups
cannot be identified by a graded isomorphism.  Thus there are
\(1+1+1+1+1+4+6=15\) classes.  The scalar extension follows from
\cref{lem:sign-reduction}.
\end{proof}

The count is a count of graded algebras, with the grading included in
the structure.  It does not assert that all fifteen underlying real
algebras remain mutually nonisomorphic after forgetting their gradings.

The phrase ``normalized left-standard'' refers to a representative obtained
after fixing a cyclic order-four block.  The \(Q_8\)-analysis has two exact
finite stages: the determinant verification selects the \(32\) admissible
representatives in the seven-sign family, and the orbit computation quotients
those representatives by homogeneous sign coboundaries and automorphisms of
\(Q_8\), giving six graded-isomorphism classes.

Whenever a result is obtained by finite verification, the verification is part
of the proof.  The elementary abelian classification and the cyclic
obstruction are developed in the text.  The appendices
record the rank-three and rank-four linear verifications, the \(D_4\)
inconsistent sign system, the \(Q_8\) seven-sign reduction, the \(Q_8\)
determinant and singularity verification, and the final \(Q_8\) orbit
computation.  The final appendix supplies the symbolic reduction and
isotopy actions for the structural proof of cyclic nonexistence.

\subsection*{The complete list}

The theorem can be summarized by grading group as follows.
\begin{center}
\begin{tabular}{>{\raggedright\arraybackslash}p{0.23\linewidth}>
{\raggedright\arraybackslash}p{0.31\linewidth}>
{\raggedright\arraybackslash}p{0.34\linewidth}}
\hline
\textbf{grading group} & \textbf{graded division classes} & \textbf{method or source}\\
\hline
\(\{e\}\) & \(\R\) & immediate\\
\(\Z_2\) & \(\C\) & order-two obstruction\\
\((\Z_2)^2\) & \(\HH\) & quaternion block\\
\(\Z_4\) & \(\T\) & order-four cyclic result from \cite{DivAlgI}\\
\((\Z_2)^3\) & \(\OO\) & finite linear system over \(\F_2\)\\
\((\Z_2)^n,\ n\ge4\) & none & rank-four obstruction\\
\(\Z_4\times\Z_2\) & \(\B_1,\B_2,\B_3,\B_4\) & \cite{DivAlgI}; \cref{prop:bison-classification}\\
\(D_4\), \(|D_4|=8\) & none & inconsistent finite sign system\\
\(Q_8\) & six graded-isomorphism classes & seven-sign normal form and exact verification\\
\(\Z_8\) & none & balanced cycles and two normal forms\\
\hline
\end{tabular}
\end{center}

\subsection*{Notation conventions}

All groups are finite.  The identity element is denoted by \(e\), except in
explicit presentations of \(Q_8\) and cyclic groups where we also use the
standard symbols \(1\) and \(a^0\).  For elementary abelian \(2\)-groups we write
the group additively and denote the identity by \(0\).  We write \(D_4\) for the
dihedral group of order \(8\), with presentation
\[
  D_4=\langle s,t:s^4=t^2=e,\ ts=s^3t\rangle .
\]
In the \(Q_8\)-section, the symbols \(i,j,k\) denote elements of the abstract
grading group \(Q_8\), not a previously fixed copy of the quaternion algebra
\(\HH\).

If \(C:G\times G\to\R^*\) is a scalar table, we write
\[
  C(a,b)=C_{\mathrm{sgn}}(a,b)C_+(a,b),
  \qquad
  C_{\mathrm{sgn}}(a,b):=\operatorname{sgn}(C(a,b)),
  \qquad
  C_+(a,b):=|C(a,b)|.
\]
For a normalized \(1\)-cochain \(\chi:G\to\R^*\), we write
\[
  (d\chi)(a,b)=\frac{\chi(a)\chi(b)}{\chi(ab)}.
\]
Thus homogeneous rescaling replaces \(C\) by the coboundary-equivalent table
\(C\,d\chi\).  The word ``cochain'' is used literally: \(\chi\) is not assumed
to be a character.

The paper is organized as follows.  Sections 2 and 3 establish the determinant
criterion, coboundary invariance, subgroup forcing, and the scalar-to-sign
reduction lemma.  Section 4 records the order-four building blocks and the
four previously classified noncyclic abelian cases.  Section 5
handles elementary abelian groups.  Section 6 proves the symmetric cyclic
\(\Z_8\) nonexistence theorem.  Sections 7 and 8 treat \(D_4\) and \(Q_8\),
respectively.  Section 9 proves unrestricted cyclic nonexistence,
and Section 10 states the resulting scope and conclusions.  The appendices
contain the exact finite verifications and the symbolic reductions used
in the cyclic proof.

\subsection*{Reproducibility of the finite verifications}

All finite verifications are exact.  A \emph{linear verification} is a
row-reduction over \(\F_2\) whose input matrix is specified by the printed
normalizations and determinant relations.  A \emph{determinant verification} is
an identity in \(\Z[y_0,\ldots,y_7]\), or a singularity witness over the exact
number field specified in the relevant appendix.  No assertion depends on
floating-point determinants, random sampling, or numerical root finding.

For the \(Q_8\)-case, the verification has the following certificate structure:
\begin{enumerate}[label=\textup{(\alph*)}]
  \item the fixed ordering of the eight group elements;
  \item the seven residual sign coordinates defining the normal-form family;
  \item the printed affine normal-form table in \ref{app:Q8-reduction};
  \item the printed list of the \(32\) admissible sign vectors;
  \item exact singularity witnesses for the remaining \(96\) sign vectors;
  \item the generators of the graded-isomorphism action, namely homogeneous
  sign coboundaries and automorphisms of \(Q_8\);
  \item the resulting six orbit representatives displayed in
  \ref{app:Q8-orbits}.
\end{enumerate}

The SageMath code printed in \ref{app:sage-Q8} and the ancillary file
\texttt{q8\_verification.sage} reproduce the \(Q_8\) determinant and
singularity verification by exact arithmetic.  The separate file
\texttt{q8\_orbits.sage}, printed in \ref{app:Q8-orbits},
performs the orbit verification.  Together these scripts construct all \(128\) seven-sign normal forms, identify precisely the
\(32\) admissible determinant-positive cases, verify exact singularity
witnesses for the remaining \(96\) cases over
\(\mathbb Q[\theta]/(\theta^4-2)\), and confirm that the admissible cases
partition into the six orbits displayed in \ref{app:Q8-orbits}.
For the cyclic case, \texttt{z8\_structural\_verify.py} checks the
linear restrictions from semilinear balance, the isotopy actions, the two
normal forms, and eight universal determinant identities.  It uses integer
arithmetic in a polynomial quotient ring, with the sign parameters left
symbolic.  The earlier exhaustive program \texttt{z8\_certificate.py}
is retained only as an independent ancillary check and is not used in
the structural proof.

\section{Scalar-twisted algebras and determinant criteria}

We now record the elementary algebraic reductions used throughout the paper.

\begin{definition}[Scalar-twisted and sign-twisted real group algebras]
Let \(G\) be a finite group with identity \(e\), and let
\[
  C:G\times G\to\R^*
\]
be normalized.  The associated scalar-twisted real group algebra \(\R_CG\) is
the real vector space with basis \(\{v_g:g\in G\}\) and multiplication
\[
  v_av_b=C(a,b)v_{ab}.
\]
If the image of \(C\) is contained in \(\{\pm1\}\), we call \(\R_CG\) a
sign-twisted real group algebra.
\end{definition}

\begin{definition}[Division property]
The algebra \(\R_CG\) has the \emph{division property} if
\[
  xy\neq0
\]
for all nonzero \(x,y\in\R_CG\).  Equivalently, every nonzero element has
injective, hence bijective, left and right multiplication operators.
\end{definition}

Let
\[
  x=\sum_{a\in G}x_av_a,
  \qquad
  y=\sum_{b\in G}y_bv_b.
\]
Then
\begin{align*}
xy
&=\sum_{a,b\in G}x_aC(a,b)y_bv_{ab} \\
&=\sum_{c\in G}\left(\sum_{a\in G}C(a,a^{-1}c)y_{a^{-1}c}x_a\right)v_c.
\end{align*}
Thus right multiplication by \(y\) is represented in the homogeneous basis by
\[
  M_C^R(y)_{c,a}=C(a,a^{-1}c)y_{a^{-1}c}.
\]
Similarly, left multiplication by \(x\) is represented by
\[
  M_C^L(x)_{c,b}=x_{cb^{-1}}C(cb^{-1},b).
\]

\begin{proposition}[Determinantal criterion]
\label{prop:determinantal-criterion}
The algebra \(\R_CG\) has no zero divisors if and only if
\[
  \det M_C^R(y)\neq0
  \qquad
  \text{for every }0\neq y\in\R^G.
\]
Equivalently,
\[
  \det M_C^L(x)\neq0
  \qquad
  \text{for every }0\neq x\in\R^G.
\]
\end{proposition}

\begin{proof}
If \(xy=0\) with \(x\neq0\) and \(y\neq0\), then \(M_C^R(y)x=0\), so
\(M_C^R(y)\) is singular.  Conversely, if \(M_C^R(y)\) is singular for some
\(0\neq y\), then there exists \(0\neq x\) with \(M_C^R(y)x=0\), hence
\(xy=0\).  The proof for left multiplication is identical.
\end{proof}

\section{Coboundaries, normalizations, and subgroup forcing}

In this section we record the elementary operations on scalar tables which do
not change the graded isomorphism class of the corresponding algebra.  The two
basic operations are homogeneous rescaling of the basis and relabelling of the
grading group by an automorphism.

\begin{definition}[Homogeneous rescaling]
Let
\[
  \R_CG=\bigoplus_{g\in G}\R v_g.
\]
A \emph{homogeneous rescaling} is a change of homogeneous basis
\[
  v_g\longmapsto v'_g=\chi(g)v_g,
\]
where
\[
  \chi:G\to\R^*,
  \qquad
  \chi(e)=1.
\]
Under this change of basis the structure constants become
\[
  C'(a,b)=C(a,b)\frac{\chi(a)\chi(b)}{\chi(ab)}.
\]
If \(\chi(g)\in\{\pm1\}\) for all \(g\in G\), we call the rescaling a
\emph{homogeneous sign normalization}.
\end{definition}

The notation \(d\chi\) denotes the usual coboundary of the normalized
\(1\)-cochain \(\chi\):
\[
  (d\chi)(a,b)=\frac{\chi(a)\chi(b)}{\chi(ab)}.
\]
Thus homogeneous rescaling replaces \(C\) by
\[
  C'=C\,d\chi.
\]
Here \(\chi\) is a normalized \(1\)-cochain, not necessarily a character.  If
\(\chi\) is a character, then \(d\chi=1\), and the scalar table does not change.
When \(\chi\) is sign-valued, one may write
\[
  (d\chi)(a,b)=\chi(a)\chi(b)\chi(ab),
\]
because \(\chi(ab)^{-1}=\chi(ab)\).  We refer to
\cite{AtiyahWall,Baba} for general background on group cohomology.

\begin{definition}[Automorphic relabelling]
Let \(\alpha\in\Aut(G)\).  The \emph{transport} of \(C\) by \(\alpha\) is the
normalized scalar table \(C^\alpha\) defined by
\[
  C^\alpha(a,b)=C(\alpha^{-1}a,\alpha^{-1}b).
\]
Equivalently, the map
\[
  v_g\longmapsto v'_{\alpha(g)}
\]
identifies \(\R_CG\) with \(\R_{C^\alpha}G\) as a graded algebra, after
relabelling the homogeneous degrees by \(\alpha\).
\end{definition}

Thus, for a fixed group \(G\), the natural equivalence relation on normalized
scalar tables is generated by
\[
  C\longmapsto C\,d\chi,
  \qquad
  C\longmapsto C^\alpha,
\]
with \(\chi:G\to\R^*\), \(\chi(e)=1\), and \(\alpha\in\Aut(G)\).  In the
sign-valued classification, we use sign-valued \(\chi\).  This loses no
graded isomorphisms: if two sign tables are related by a real homogeneous
rescaling, then its absolute values define a homomorphism
\(G\to\R_{>0}\), which is trivial because \(G\) is finite.  This is
therefore precisely the fixed-group version of graded algebra isomorphism.

\begin{definition}[Sign-reducible scalar table]
Let
\[
  C:G\times G\to\R^*
\]
be a normalized scalar table.  Write
\[
  C(a,b)=C_{\mathrm{sgn}}(a,b)C_+(a,b),
\]
where
\[
  C_{\mathrm{sgn}}(a,b)=\operatorname{sgn}(C(a,b))\in\{\pm1\},
  \qquad
  C_+(a,b)=|C(a,b)|\in\R_{>0}.
\]
We say that \(C\) is \emph{sign-reducible} if there exists a function
\[
  \lambda:G\to\R_{>0},
  \qquad
  \lambda(e)=1,
\]
such that
\[
  C_+(a,b)=\frac{\lambda(ab)}{\lambda(a)\lambda(b)}
  \qquad(a,b\in G).
\]
Equivalently,
\[
  C_+^{-1}=d\lambda,
\]
where
\[
  (d\lambda)(a,b)=\frac{\lambda(a)\lambda(b)}{\lambda(ab)}.
\]
\end{definition}

\begin{lemma}[Reduction from real scalar constants to signs]
\label{lem:sign-reduction}
Let \(C:G\times G\to\R^*\) be a normalized sign-reducible scalar table.  Then
\(\R_CG\) is graded-isomorphic, by a homogeneous real rescaling, to the
sign-twisted algebra \(\R_{C_{\mathrm{sgn}}}G\).  In particular,
\(\R_CG\) has no zero divisors if and only if \(\R_{C_{\mathrm{sgn}}}G\) has no
zero divisors.
\end{lemma}

\begin{proof}
Choose \(\lambda:G\to\R_{>0}\) with
\[
  C_+(a,b)=\frac{\lambda(ab)}{\lambda(a)\lambda(b)}.
\]
Set
\[
  v'_g=\lambda(g)v_g.
\]
Then
\begin{align*}
  v'_av'_b
  &=\lambda(a)\lambda(b)C(a,b)v_{ab} \\
  &=\lambda(a)\lambda(b)C_{\mathrm{sgn}}(a,b)C_+(a,b)v_{ab} \\
  &=C_{\mathrm{sgn}}(a,b)\lambda(ab)v_{ab} \\
  &=C_{\mathrm{sgn}}(a,b)v'_{ab}.
\end{align*}
Thus the rescaled homogeneous basis has sign-valued structure constants
\(C_{\mathrm{sgn}}\).  The rescaling is a graded algebra isomorphism, and
therefore preserves the zero-divisor property.
\end{proof}

\begin{remark}
The sign-reducibility hypothesis is automatic when the positive part \(C_+\)
is a positive \(2\)-cocycle.  Indeed, for a finite group \(G\), the group
\(\R_{>0}\) is uniquely divisible.  Hence
\[
  H^2(G,\R_{>0})=0
\]
for the trivial action.  Therefore every positive \(2\)-cocycle is a
coboundary.  In the fully nonassociative setting of an arbitrary scalar table,
however, a positive \(2\)-cochain need not be a coboundary.  Thus
\cref{lem:sign-reduction} states exactly the generality in which scalar-valued
structure constants reduce rigorously to signs.
\end{remark}

\begin{lemma}[Coboundary invariance]
\label{lem:coboundary-invariance}
Let \(\chi:G\to\R^*\) be a normalized \(1\)-cochain and let
\[
  C'=C\,d\chi.
\]
Then
\[
  \det M_{C'}^R(y)=\det M_C^R(y'),
  \qquad
  y'_b=\chi(b)y_b.
\]
In particular, \(\R_CG\) has no zero divisors if and only if \(\R_{C'}G\) has
no zero divisors.
\end{lemma}

\begin{proof}
We compute
\begin{align*}
M^R_{C'}(y)_{c,a}
&=C'(a,a^{-1}c)y_{a^{-1}c} \\
&=C(a,a^{-1}c)
  \frac{\chi(a)\chi(a^{-1}c)}{\chi(c)}y_{a^{-1}c}.
\end{align*}
Let
\[
  y'_b=\chi(b)y_b,
\]
and let
\[
  D_\chi=\operatorname{diag}(\chi(g))_{g\in G}.
\]
Then
\[
  M^R_{C'}(y)=D_\chi^{-1}M_C^R(y')D_\chi.
\]
Taking determinants gives
\[
  \det M_{C'}^R(y)=\det M_C^R(y').
\]
Since \(y\mapsto y'\) is an invertible linear change of variables on \(\R^G\),
the determinant is nonzero away from the origin for \(C'\) if and only if it is
nonzero away from the origin for \(C\).  The zero-divisor property is therefore
unchanged.
\end{proof}

\begin{lemma}[Automorphism invariance]
\label{lem:automorphism-invariance}
Let \(\alpha\in\Aut(G)\), and let \(C^\alpha\) be the transported table
\[
  C^\alpha(a,b)=C(\alpha^{-1}a,\alpha^{-1}b).
\]
Then \(\R_CG\) has no zero divisors if and only if \(\R_{C^\alpha}G\) has no
zero divisors.
\end{lemma}

\begin{proof}
The map
\[
  \Phi:\R_CG\longrightarrow \R_{C^\alpha}G,
  \qquad
  \Phi(v_g)=v'_{\alpha(g)}
\]
is a graded algebra isomorphism.  Indeed,
\[
  \Phi(v_av_b)
  =
  C(a,b)v'_{\alpha(ab)}
\]
while
\[
  \Phi(v_a)\Phi(v_b)
  =
  v'_{\alpha(a)}v'_{\alpha(b)}
  =
  C^\alpha(\alpha(a),\alpha(b))v'_{\alpha(a)\alpha(b)}
  =
  C(a,b)v'_{\alpha(ab)}.
\]
Thus \(\Phi\) preserves products.  Since zero divisors are preserved by algebra
isomorphism, the result follows.
\end{proof}

\begin{lemma}[Subgroup inheritance]
\label{lem:subgroup-inheritance}
Let \(H\leq G\).  Then
\[
  \A_H=\bigoplus_{h\in H}\R v_h
\]
is a subalgebra of \(\R_CG\).  If \(\R_CG\) has no zero divisors, then
\(\A_H\) has no zero divisors.
\end{lemma}

\begin{proof}
If \(a,b\in H\), then \(ab\in H\), and therefore
\[
  v_av_b=C(a,b)v_{ab}\in\A_H.
\]
Thus \(\A_H\) is a subalgebra.  If \(0\neq x,y\in\A_H\), then \(x,y\) are also
nonzero elements of \(\R_CG\).  Since \(\R_CG\) has no zero divisors, one has
\[
  xy\neq0.
\]
Hence \(\A_H\) has no zero divisors.
\end{proof}

\begin{corollary}[Order-two obstruction]
\label{cor:order-two-obstruction}
Let \(C\) be a normalized sign table and let \(h\neq e\) have order two.
If \(\R_CG\) has no zero divisors, then
\[
  C(h,h)=-1.
\]
\end{corollary}

\begin{proof}
Since \(h^2=e\), we have
\[
  v_h^2=C(h,h)v_e.
\]
If \(C(h,h)=1\), then
\[
  (v_e+v_h)(v_e-v_h)
  =
  v_e^2-v_h^2
  =
  v_e-v_e
  =
  0.
\]
Both factors are nonzero, contradicting the absence of zero divisors.  Therefore
\(C(h,h)=-1\).
\end{proof}

\section{The order-four blocks and the abelian classification input}
\label{sec:order-four-blocks}

The subgroup inheritance principle shows that small subgroups impose rigid
local structures.  We record the two order-four blocks used later.  Throughout
this section, uniqueness is understood up to graded algebra isomorphism, that
is, up to homogeneous sign coboundary and automorphism of the grading group.

\subsection{The quaternion block}

\begin{proposition}[The \((\Z_2)^2\)-block]
\label{prop:quaternion-block}
Let \(G=(\Z_2)^2\).  If \(\R_CG\) is a sign-twisted real division algebra, then,
after homogeneous sign normalization and relabelling of the three nonzero
elements of \(G\), \(\R_CG\) is the quaternion algebra \(\HH\) with its standard
\((\Z_2)^2\)-grading.
\end{proposition}

\begin{proof}
Write \(G=\{0,a,b,c\}\), with \(c=a+b\), additively.  By
\cref{cor:order-two-obstruction},
\[
  C(a,a)=C(b,b)=C(c,c)=-1.
\]
We prove that the remaining signs are quaternionic up to homogeneous sign
rescaling.

Let \(u,v\) be distinct nonzero elements and put \(w=u+v\).  Apply the
right-multiplication test to \(y=pv_u+qv_v\) on the plane
\(\Span\{v_0,v_w\}\).  With ordered bases \((v_0,v_w)\) and \((v_u,v_v)\), the
block is
\[
  \begin{pmatrix}
    p & qC(w,v)\\
    q & pC(w,u)
  \end{pmatrix},
\]
whose determinant is \(p^2C(w,u)-q^2C(w,v)\).  Nonvanishing for every
\((p,q)\neq(0,0)\) forces
\[
  C(w,u)=-C(w,v).                         \tag{4.1}
\]
Taking \((u,v,w)=(a,b,c),(a,c,b),(b,c,a)\), we obtain
\begin{align*}
  C(c,a)&=-C(c,b),\\
  C(b,a)&=-C(b,c),\\
  C(a,b)&=-C(a,c).                         \tag{4.2}
\end{align*}

A homogeneous sign rescaling
\[
  v_g\mapsto \epsilon_gv_g,
  \qquad \epsilon_g\in\{\pm1\},
  \qquad \epsilon_0=1,
\]
replaces \(C(x,y)\) by \(C(x,y)\epsilon_x\epsilon_y/\epsilon_{x+y}\).  Choose
\(\epsilon_c\) so that \(v_av_b=v_c\), i.e. \(C(a,b)=1\).  Then \((4.2)\)
gives \(C(a,c)=-1\), hence \(v_av_c=-v_b\).  The remaining equations in
\((4.2)\), together with \(v_a^2=v_b^2=v_c^2=-1\), give
\[
  v_bv_a=-v_c,
  \qquad
  v_bv_c=v_a,
  \qquad
  v_cv_b=-v_a,
  \qquad
  v_cv_a=v_b.
\]
Thus the table is the standard quaternion table under
\(v_a=i\), \(v_b=j\), \(v_c=k\).  Hence \(\R_CG\cong\HH\) as a graded algebra.
\end{proof}

\subsection{The tesseranion block}

For
\[
  G=\Z_4=\langle q:q^4=e\rangle,
\]
the normalized left-standard sign-twisted division algebra is the tesseranion
algebra \(\T\), introduced in \cite{DivAlgI}.  Since this block is used as a
forced subgroup obstruction throughout the paper, we recall its table
explicitly.  It has real basis
\[
  1,\quad w,\quad w^2,\quad w^3:=w\cdot w^2,
\]
and multiplication
\[
  v_av_b=C_{\T}(a,b)v_{a+b\;({\rm mod}\;4)},
\]
where
\[
\begin{array}{c|rrrr}
C_{\T} &0&1&2&3\\
\hline
0&1&1&1&1\\
1&1&1&1&-1\\
2&1&-1&-1&1\\
3&1&1&-1&1
\end{array}.
\]
Thus
\[
  w\cdot w=w^2,\qquad
  w\cdot w^2=w^3,\qquad
  w\cdot w^3=-1,
\]
while
\[
  (w^2)^2=-1,\qquad
  w^2\cdot w=-w^3.
\]

\begin{proposition}[The cyclic order-four block]
\label{prop:tesseranion-block}
Let \(G=\Z_4\).  Up to homogeneous sign normalization and automorphism of
\(\Z_4\), the unique sign-twisted real division algebra in normalized
left-standard form is the table \(C_{\T}\) displayed above.  Conversely,
\(\R_{C_{\T}}\Z_4\) has no zero divisors.
\end{proposition}

\begin{proof}
The classification statement is the order-four cyclic case of
\cite{DivAlgI}.  For convenience, we recall the determinant verification for
the displayed table.  If
\[
  y=y_0+y_1w+y_2w^2+y_3w^3,
\]
then direct substitution into \cref{prop:determinantal-criterion} gives
\[
  \det M^R_{C_{\T}}(y)
  =
  (y_0^2+y_2^2)^2+(y_1^2+y_3^2)^2.
\]
The same identity holds for left multiplication.  This polynomial is strictly
positive for every nonzero \(y\).  Hence \(\R_{C_{\T}}\Z_4\) has no zero
divisors.
\end{proof}

\begin{convention}[Left-standard cyclic normalization]
\label{conv:left-standard}
Let \(\langle q\rangle\cong\Z_4\) be a cyclic subgroup of a grading group.  A
sign table is said to be \emph{left-standard} on \(\langle q\rangle\) if, in
the ordered basis
\[
  (1,q,q^2,q^3),
\]
its restriction to \(\langle q\rangle\times\langle q\rangle\) is the displayed
tesseranion table \(C_{\T}\).  A cyclic restriction is said to be
\emph{of tesseranion type} if it is obtained from \(C_{\T}\) by a homogeneous
sign coboundary and, possibly, by the automorphism \(q\mapsto q^{-1}\) of
\(\Z_4\).  By \cref{lem:coboundary-invariance} and
\cref{lem:automorphism-invariance}, this distinction affects the chosen
normal form but not the division property.
\end{convention}

\subsection{The four previously classified noncyclic abelian cases}

Write the degrees of \(\Z_4\times\Z_2\) in the order
\[
 (0,0),(1,0),(2,0),(3,0),(0,1),(1,1),(2,1),(3,1),
\]
and label them \(0,\ldots,7\).  With the product of degrees taken
componentwise, define the sign table
\begin{equation}
\begin{array}{c|rrrrrrrr}
 C_{a,b,d}&0&1&2&3&4&5&6&7\\\hline
0&1&1&1&1&1&1&1&1\\
1&1&1&1&-1&-b&d&-b&-d\\
2&1&-1&-1&1&-1&1&1&-1\\
3&1&1&-1&1&-b&d&b&d\\
4&1&1&1&1&-1&-1&-1&-1\\
5&1&-ad&-1&-ad&b&a&-b&a\\
6&1&1&-1&-1&1&1&-1&-1\\
7&1&ad&1&-ad&b&-a&b&a
\end{array}
\label{eq:bison-table}
\end{equation}
The four algebras \(\B_i\) are given by
\[
\begin{array}{c|rrr}
 &a&b&d\\\hline
 \B_1&1&1&-1\\
 \B_2&1&-1&-1\\
 \B_3&1&1&1\\
 \B_4&-1&1&-1
\end{array}
\]
These are the left-standard bison tables of
\cite[Theorem 5 and Table XI]{DivAlgI}, with its parameters
\((\alpha_0,\alpha_1,\delta_0)\) renamed \((a,b,d)\).

\begin{proposition}[The previously classified \(\Z_4\times\Z_2\) case]
\label{prop:bison-classification}
Every sign-twisted real division algebra graded by
\(\Z_4\times\Z_2\) is graded-isomorphic to exactly one of
\(\B_1,\B_2,\B_3,\B_4\).
\end{proposition}

\begin{proof}
The homogeneous left-standard reduction in \cite[Section 7]{DivAlgI}
gives precisely these four tables; their underlying real algebras
are pairwise nonisomorphic by \cite[Theorem 5]{DivAlgI}.
This proves exhaustiveness and distinction also for graded isomorphism.
For existence, all four tables satisfy
\[
 \det L_y=\det R_y=
 \left[(y_0^2+y_2^2+y_4^2+y_6^2)^2+
       (y_1^2+y_3^2+y_5^2+y_7^2)^2\right]^2>0
 \qquad(y\neq0).
\]
The ancillary file \texttt{bison\_verification.py} checks this
identity directly for the printed tables using integer polynomial
arithmetic.
\end{proof}

\section{Elementary abelian groups}

Let
\[
  G=(\Z_2)^n
\]
be written additively.  Every sign table can be written uniquely in the form
\[
  C(x,y)=(-1)^{f(x,y)},
  \qquad
  f:G\times G\to\F_2.
\]
The normalization condition
\[
  C(0,g)=C(g,0)=1
\]
is equivalent to
\[
  f(0,g)=f(g,0)=0
  \qquad(g\in G).
\]
A homogeneous sign coboundary corresponds to replacing \(f\) by
\[
  f+d\lambda,
  \qquad
  (d\lambda)(x,y)=\lambda(x)+\lambda(y)+\lambda(x+y),
\]
where
\[
  \lambda:G\to\F_2,
  \qquad
  \lambda(0)=0.
\]
The automorphism group \(\Aut(G)=\operatorname{GL}_n(\F_2)\) acts by
\[
  f^\alpha(x,y)=f(\alpha^{-1}x,\alpha^{-1}y).
\]
Thus classification in this section is taken up to the equivalence generated
by homogeneous sign coboundaries and \(\operatorname{GL}_n(\F_2)\).

\subsection{The two-component block condition}

\begin{proposition}[Block condition]
\label{prop:block-condition}
Assume that \(\R_CG\) has no zero divisors.  Then for every \(a,b,c\in G\)
with \(b\neq c\), one has
\begin{equation}
\label{eq:blockcondition}
  f(a,b)+f(a+b+c,b)+f(a,c)+f(a+b+c,c)=1.
\end{equation}
\end{proposition}

\begin{proof}
Let
\[
  y=pv_b+qv_c,
  \qquad b\neq c.
\]
Right multiplication by \(y\) maps
\[
  \Span\{v_a,v_{a+b+c}\}
\]
into
\[
  \Span\{v_{a+b},v_{a+c}\}.
\]
Indeed,
\[
  v_ay
  =
  pC(a,b)v_{a+b}+qC(a,c)v_{a+c},
\]
while
\[
  v_{a+b+c}y
  =
  pC(a+b+c,b)v_{a+c}
  +
  qC(a+b+c,c)v_{a+b}.
\]
With respect to the ordered bases
\[
  (v_a,v_{a+b+c})
  \qquad\text{and}\qquad
  (v_{a+b},v_{a+c}),
\]
the corresponding \(2\times2\) block is
\[
\begin{pmatrix}
 pC(a,b) & qC(a+b+c,c)\\
 qC(a,c) & pC(a+b+c,b)
\end{pmatrix}.
\]
Its determinant is
\[
  p^2C(a,b)C(a+b+c,b)
  -
  q^2C(a,c)C(a+b+c,c).
\]
Since \(\R_CG\) has no zero divisors, this determinant cannot vanish for any
nonzero pair \((p,q)\).  Therefore the two signs
\[
  C(a,b)C(a+b+c,b)
  \qquad\text{and}\qquad
  C(a,c)C(a+b+c,c)
\]
must be opposite.  Equivalently,
\[
  C(a,b)C(a+b+c,b)
  =
  -C(a,c)C(a+b+c,c).
\]
Writing \(C(x,y)=(-1)^{f(x,y)}\), this is precisely
\[
  f(a,b)+f(a+b+c,b)+f(a,c)+f(a+b+c,c)=1
\]
in \(\F_2\).
\end{proof}

\subsection{Ranks zero through three}

\begin{proposition}[Low-rank elementary abelian cases]
\label{prop:elementary-low-rank}
For \(G=(\Z_2)^n\) with \(0\leq n\leq3\), the sign-twisted real division
algebras are, up to graded algebra isomorphism,
\[
  \R,\qquad \C,\qquad \HH,\qquad \OO,
\]
respectively.
\end{proposition}

\begin{proof}
For \(n=0\), the group is trivial and the algebra is \(\R\).

For \(n=1\), let \(G=\{0,a\}\).  By the order-two obstruction,
\[
  C(a,a)=-1.
\]
Thus, after writing \(i=v_a\), one has
\[
  i^2=-1,
\]
and the algebra is \(\C\).

For \(n=2\), the result is exactly the quaternion block of
\cref{prop:quaternion-block}.  Hence the algebra is graded-isomorphic to
\(\HH\) with its standard \((\Z_2)^2\)-grading.

It remains to consider \(n=3\).  Let \(G=(\Z_2)^3\).  The block condition
\eqref{eq:blockcondition}, together with normalization, is a finite affine
linear system over \(\F_2\) in the values \(f(x,y)\).  \ref{app:rank3}
records an exact \(\F_2\)-linear verification for this system.  The verification
has two conclusions.  First, the solution space of the block equations is an
affine space of dimension \(4\).  Second, this affine space is exactly one
translate of the image of the normalized coboundary map
\[
  \lambda\longmapsto d\lambda,
  \qquad
  (d\lambda)(x,y)=\lambda(x)+\lambda(y)+\lambda(x+y).
\]
The coboundary image has dimension \(4\), because the normalized functions
\(\lambda:G\to\F_2\), \(\lambda(0)=0\), form a \(7\)-dimensional vector space
and the kernel is the \(3\)-dimensional space of linear maps \(G\to\F_2\).
A representative of the affine solution space is the standard octonion sign
table associated to the usual \((\Z_2)^3\)-grading of \(\OO\).  Therefore every
sign-twisted division algebra graded by \((\Z_2)^3\) is graded-isomorphic to
\(\OO\).

\end{proof}

\begin{remark}
The rank-three computation is included as a reproducible exact verification in
\ref{app:rank3}.  No numerical approximation is involved.
\end{remark}

\subsection{The rank-four obstruction}

\begin{theorem}[Rank-four obstruction]
\label{thm:rank-four-obstruction}
The system \eqref{eq:blockcondition} has no solution for
\[
  G=(\Z_2)^4.
\]
Consequently, no sign-twisted real division algebra \(\R_C(\Z_2)^n\) exists for
\(n\geq4\).
\end{theorem}

\begin{proof}
Let
\[
  e_1,e_2,e_3,e_4
\]
be a basis of \((\Z_2)^4\).  For \(a,b,c\in G\) with \(b\neq c\), let
\(B(a;b,c)\) denote the instance of \eqref{eq:blockcondition} with parameters
\((a,b,c)\).

Consider the following fifteen equations:
\begin{align*}
&B(0;e_2,e_1+e_3),\quad
B(0;e_2,e_1+e_4),\\
&B(0;e_1+e_3,e_1+e_2+e_3),\\
&B(0;e_2+e_3,e_1+e_2+e_3),\\
&B(0;e_1+e_4,e_2+e_3),\\
&B(e_1;e_2,e_3),\quad
B(e_1;e_2,e_4),\\
&B(e_1;e_3,e_1+e_2+e_3),\\
&B(e_1;e_2+e_3,e_4),\\
&B(e_2;0,e_1+e_3),\quad
B(e_2;0,e_1+e_4),\\
&B(e_2;e_3,e_1+e_4),\\
&B(e_1+e_2;0,e_3),\quad
B(e_1+e_2;0,e_4),\\
&B(e_1+e_2;e_3,e_4).
\end{align*}
We sum these fifteen equations in \(\F_2\).  By direct inspection, every term
\(f(x,y)\) occurring on the left-hand side appears an even number of times.
Hence the total left-hand side is \(0\) in \(\F_2\).  The right-hand side is the
sum of fifteen copies of \(1\), hence is
\[
  15\equiv 1 \pmod 2.
\]
The sum therefore gives
\[
  0=1
\]
in \(\F_2\), a contradiction.  Thus the block system has no solution for
\((\Z_2)^4\).

If \(n\geq4\), then \((\Z_2)^n\) contains a subgroup isomorphic to
\((\Z_2)^4\).  By subgroup inheritance, any division algebra graded by
\((\Z_2)^n\) would restrict to a division algebra graded by that subgroup,
contradicting the rank-four obstruction.  Hence no such algebra exists for
\(n\geq4\).
\end{proof}

\begin{corollary}[Elementary abelian classification]
\label{cor:elementary-abelian-classification}
Let \(G=(\Z_2)^n\).  Then \(\R_CG\) can have no zero divisors only for
\[
  n=0,1,2,3.
\]
In these ranks the resulting sign-twisted real division algebras are,
respectively,
\[
  \R,
  \qquad
  \C,
  \qquad
  \HH,
  \qquad
  \OO,
\]
up to homogeneous sign coboundary and automorphism of the grading group.
Equivalently, they are unique up to graded algebra isomorphism.
\end{corollary}

\begin{remark}
The nonexistence for \(n\geq4\) is consistent with the Hopf--Kervaire--Bott--Milnor dimension theorem, since
\[
  \dim_\R \R_C(\Z_2)^n=2^n.
\]
The point of the proof above is that rank four is ruled out internally by an
explicit inconsistent linear system over \(\F_2\), before appealing to the
topological dimension restriction.
\end{remark}

\section{The cyclic group \texorpdfstring{\(\Z_8\)}{Z8} under symmetric associator}
\label{sec:Z8-symmetric}

This section treats the cyclic order-eight case under a symmetry assumption on
the homogeneous associator.  Let \(G\) be a finite group and let \(C\) be a
normalized sign table.  For homogeneous basis elements, define the
\emph{associator ratio} by
\[
  v_x(v_yv_z)=r(x,y,z)(v_xv_y)v_z.
\]
Equivalently,
\[
  r(x,y,z)
  =
  \frac{C(y,z)C(x,yz)}{C(x,y)C(xy,z)}.
\]
Since \(C\) is sign-valued, one has
\[
  r(x,y,z)\in\{\pm1\}.
\]
We say that \(C\) satisfies the \emph{symmetric associator condition} if
\[
  r(x,y,z)=r(y,x,z)
  \qquad(x,y,z\in G).
\]

This symmetry gives a conceptual special case of the unrestricted theorem
proved in Section 9.  It is invariant under homogeneous coboundary changes
and forces a two-eigenspace decomposition for the left-shift operator.
The argument below is retained as a direct proof for this subcase;
\cref{thm:Z8-unrestricted} subsequently removes the symmetry hypothesis
by the balanced-cycle and isotopy argument.

\begin{lemma}[Consequence of cyclic associator symmetry]
\label{lem:cyclic-commutation}
Let \(G=\langle a\rangle\) be cyclic, and suppose that
\[
  r(x,y,z)=r(y,x,z)
\]
for all \(x,y,z\in G\).  For each integer \(m\), there is a sign
\[
  q_m\in\{\pm1\}
\]
such that
\[
  T_{a^m}T_a=q_mT_aT_{a^m},
\]
where \(T_g\) denotes left multiplication by \(v_g\).  More precisely,
\[
  q_m=\frac{C(a^m,a)}{C(a,a^m)}.
\]
\end{lemma}

\begin{proof}
Fix \(m\).  For every homogeneous basis vector \(v_z\), the associator identity
gives
\[
  v_{a^m}(v_av_z)
  =
  r(a^m,a,z)(v_{a^m}v_a)v_z.
\]
Since \(G\) is cyclic, it is abelian, and therefore
\[
  a^ma=aa^m.
\]
Thus
\[
  v_{a^m}v_a=C(a^m,a)v_{a^{m+1}},
  \qquad
  v_av_{a^m}=C(a,a^m)v_{a^{m+1}}.
\]
Using the symmetry
\[
  r(a^m,a,z)=r(a,a^m,z),
\]
we obtain
\[
  v_{a^m}(v_av_z)
  =
  \frac{C(a^m,a)}{C(a,a^m)}\,v_a(v_{a^m}v_z).
\]
Since this identity holds for every homogeneous basis vector \(v_z\), it holds
as an operator identity.  Hence
\[
  T_{a^m}T_a=q_mT_aT_{a^m},
  \qquad
  q_m=\frac{C(a^m,a)}{C(a,a^m)}.
\]
Because the table is sign-valued, \(q_m\in\{\pm1\}\).
\end{proof}

\begin{lemma}[Cyclic left-shift normalization]
\label{lem:cyclic-standard-normalization}
Let
\[
  G=\langle a:a^8=e\rangle
\]
and let \(C:G\times G\to\{\pm1\}\) be a normalized sign table.  After a
homogeneous sign rescaling, one may assume
\[
  v_av_{a^k}=v_{a^{k+1}}\quad(0\leq k\leq6),
  \qquad
  v_av_{a^7}=\tau v_e
\]
for a sign \(\tau\in\{\pm1\}\).  In this normalization,
\[
  T_a^8=\tau I,
\]
where \(T_a\) denotes left multiplication by \(v_a\).  This normalization
preserves the division property and the symmetric associator condition
\[
  r(x,y,z)=r(y,x,z).
\]
No compatibility with a previously fixed tesseranion normal form on
\(\langle a^2\rangle\) is asserted or needed here.
\end{lemma}

\begin{proof}
Homogeneous sign rescaling replaces \(C\) by \(C\,d\chi\), hence preserves the
zero-divisor property by \cref{lem:coboundary-invariance}.  The associator
quotient
\[
  r(x,y,z)=\frac{C(y,z)C(x,yz)}{C(x,y)C(xy,z)}
\]
is unchanged by multiplication of \(C\) by a coboundary, since the coboundary
factors cancel.  Thus the symmetric associator condition is also preserved.

We now choose the rescaling recursively.  Put \(v'_e=v_e\), and choose
\(v'_a\) arbitrarily among \(\pm v_a\).  Having chosen \(v'_{a^k}\) for
\(0\leq k\leq 7\), define the signs of \(v'_{a^{k+1}}\), for
\(0\leq k\leq6\), successively so that
\[
  v'_av'_{a^k}=v'_{a^{k+1}}.
\]
This determines the seven consecutive left products with left factor \(a\). The
remaining product has the form
\[
  v'_av'_{a^7}=\tau v'_e
\]
for a uniquely determined sign \(\tau\in\{\pm1\}\).  Therefore, in the ordered
basis
\[
  v'_e,v'_a,v'_{a^2},\ldots,v'_{a^7},
\]
the operator \(T_a\) is a cyclic shift with wrap-around sign \(\tau\), and hence
\(T_a^8=\tau I\).
\end{proof}

Now let
\[
  G=\langle a:a^8=e\rangle\cong\Z_8.
\]
We work in the cyclic standard normal form of
\cref{lem:cyclic-standard-normalization}.  Thus
\[
  v_av_{a^k}=v_{a^{k+1}}
  \quad(0\leq k\leq6),
  \qquad
  v_av_{a^7}=\tau v_e,
  \qquad
  \tau\in\{\pm1\}.
\]
Let \(T_a\) denote left multiplication by \(v_a\).  Then
\[
  T_a^8=\tau I.
\]
After extending scalars to \(\C\), the operator \(T_a\) has eight distinct
eigenvalues, namely the roots of
\[
  Y^8-\tau=0.
\]
For such a root \(\omega\), choose a nonzero eigenvector
\[
  z_\omega\in(\R_CG)\otimes_\R\C
\]
such that
\[
  T_az_\omega=\omega z_\omega.
\]

By \cref{lem:cyclic-commutation}, for every \(m\in\{0,\ldots,7\}\) there is a
sign \(q_m\in\{\pm1\}\) such that
\[
  T_{a^m}T_a=q_mT_aT_{a^m}.
\]
Hence, if \(T_{a^m}z_\omega\neq0\), then
\[
  T_a(T_{a^m}z_\omega)
  =
  q_m\omega\,T_{a^m}z_\omega.
\]
Therefore \(T_{a^m}\) sends the \(\omega\)-eigenspace of \(T_a\) to the
\(q_m\omega\)-eigenspace.  Define
\[
  P_+=\{m\in\{0,\ldots,7\}:q_m=1\},
  \qquad
  P_-=\{m\in\{0,\ldots,7\}:q_m=-1\}.
\]
Then \(P_+\cup P_-=\{0,\ldots,7\}\), and therefore at least one of these two
sets has cardinality at least four.

\begin{theorem}[Cyclic symmetric \(\Z_8\)-nonexistence]
\label{thm:Z8-nonexistence}
Under the symmetric associator hypothesis
\[
  r(x,y,z)=r(y,x,z),
\]
no sign-twisted real algebra \(\R_C\Z_8\) satisfying this hypothesis has no
zero divisors.
\end{theorem}

\begin{proof}
Let
\[
  x=\sum_{m=0}^{7}x_m v_{a^m},
  \qquad x_m\in\R.
\]
We complexify the algebra and restrict left multiplication by \(x\) to the
two-dimensional complex subspace
\[
  E_\omega=\C z_\omega\oplus\C z_{-\omega}.
\]
The terms \(T_{a^m}\) with \(m\in P_+\) preserve each of the two eigenspaces
\[
  \C z_\omega,
  \qquad
  \C z_{-\omega},
\]
whereas the terms with \(m\in P_-\) interchange them.  Consequently, with
respect to the ordered basis \((z_\omega,z_{-\omega})\), the restriction of
left multiplication by \(x\) has the form
\[
  L_x|_{E_\omega}
  =
  \begin{pmatrix}
    L_+(\omega;x) & L_-(-\omega;x)\\
    L_-(\omega;x) & L_+(-\omega;x)
  \end{pmatrix},
\]
where \(L_+(\omega;x)\) is a complex linear form in the real variables
\[
  \{x_m:m\in P_+\},
\]
and \(L_-(\omega;x)\) is a complex linear form in the real variables
\[
  \{x_m:m\in P_-\}.
\]

Suppose first that
\[
  |P_+|\geq4.
\]
Choose \(x\) supported on \(P_+\).  Then the above matrix becomes diagonal:
\[
  L_x|_{E_\omega}
  =
  \begin{pmatrix}
    L_+(\omega;x) & 0\\
    0 & L_+(-\omega;x)
  \end{pmatrix}.
\]
The condition
\[
  L_+(\omega;x)=0
\]
is one complex linear equation in at least four real variables.  Equivalently,
it imposes at most two real linear conditions.  Therefore there exists a
nonzero real vector \(x\), supported on \(P_+\), such that
\[
  L_+(\omega;x)=0.
\]
Since the coefficients \(x_m\) are real and not all zero, the element
\[
  x=\sum_m x_m v_{a^m}
\]
is a nonzero element of the original real algebra.  For this nonzero \(x\), the
diagonal block \(L_x|_{E_\omega}\) is singular.  Hence the complexified operator
\(L_x\otimes_\R\C\) is singular.  Since a real matrix is singular over \(\R\) if
and only if its complexification is singular over \(\C\), the real operator
\(L_x\) is singular.

Now suppose instead that
\[
  |P_-|\geq4.
\]
Choose \(x\) supported on \(P_-\).  Then the matrix becomes antidiagonal:
\[
  L_x|_{E_\omega}
  =
  \begin{pmatrix}
    0 & L_-(-\omega;x)\\
    L_-(\omega;x) & 0
  \end{pmatrix}.
\]
Again, the equation
\[
  L_-(\omega;x)=0
\]
is one complex linear equation in at least four real variables.  Hence there
exists a nonzero real vector \(x\), supported on \(P_-\), such that
\[
  L_-(\omega;x)=0.
\]
Again the coefficients are real and not all zero, so the corresponding element
\(x\) is nonzero in the original real algebra.  For this nonzero \(x\), the
antidiagonal block is singular.  Thus \(L_x\otimes_\R\C\) is singular, and
consequently \(L_x\) is singular over \(\R\).

In either case, there exists a nonzero element \(x\in\R_C\Z_8\) whose left
multiplication operator is singular.  Therefore there exists a nonzero
\(y\in\R_C\Z_8\) with
\[
  xy=0.
\]
Thus \(\R_C\Z_8\) has a zero divisor and is not of division type.
\end{proof}

\begin{remark}
The eigenspace argument uses the stated symmetry.  Unrestricted
nonexistence is established independently in \cref{thm:Z8-unrestricted},
using semilinear balance, homogeneous principal isotopy, and the
universal identities \eqref{eq:Z8-products-I}--\eqref{eq:Z8-final-II}.
\end{remark}

\section{The dihedral group \texorpdfstring{\(D_4\)}{D4}}
\label{sec:D4}

We use the presentation
\[
  D_4=\langle s,t:s^4=t^2=e,\ ts=s^3t\rangle.
\]
Thus \(s\) is the rotation of order four and \(t\) is a reflection.  We order
the elements as
\[
  e,\quad s,\quad s^2,\quad s^3,\quad t,\quad ts,\quad ts^2,\quad ts^3.
\]
We prove that no sign-twisted real algebra graded by \(D_4\) can have the
division property.

Assume, for contradiction, that
\[
  C:D_4\times D_4\to\{\pm1\}
\]
is a normalized sign table such that \(\R_CD_4\) has no zero divisors.  Write
\[
  C(g,h)=(-1)^{f(g,h)},
  \qquad f(g,h)\in\F_2.
\]
By subgroup inheritance, the restriction to
\[
  \langle s\rangle=\{e,s,s^2,s^3\}\cong\Z_4
\]
must be of tesseranion type.  After a homogeneous sign normalization we may
assume that this restriction is the left-standard tesseranion table
\(C_{\T}\).  The following residual-gauge observation justifies the second
normalization used in the finite contradiction.

\begin{lemma}[Compatible order-four normalizations]
\label{lem:D4-compatible-normalization}
After fixing the left-standard tesseranion block on \(\langle s\rangle\), the
remaining homogeneous sign rescalings which are trivial on \(\langle s\rangle\)
allow one to put the restriction to
\[
  \langle s^2,t\rangle=\{e,s^2,t,ts^2\}\cong\Z_2\times\Z_2
\]
in the quaternionic convention used in \ref{app:D4}, without changing
the already fixed \(\langle s\rangle\)-block.
\end{lemma}

\begin{proof}
The restriction to \(\langle s^2,t\rangle\) must be a quaternionic
\((\Z_2)^2\)-block by subgroup inheritance and
\cref{prop:quaternion-block}.  Since the element \(s^2\) already belongs to the
fixed cyclic block \(\langle s\rangle\), we are not free to rescale \(v_{s^2}\).
However, after the \(\langle s\rangle\)-block has been fixed, we may still
rescale
\[
  v_t\mapsto \eta v_t,
  \qquad
  v_{ts^2}\mapsto \zeta v_{ts^2},
  \qquad
  \eta,\zeta\in\{\pm1\},
\]
while leaving \(v_e,v_s,v_{s^2},v_{s^3}\) unchanged.  This operation has no
effect on products internal to \(\langle s\rangle\).

We show explicitly that the two residual signs are enough to choose the desired
quaternionic convention.  Write the original signs on
\(\langle s^2,t\rangle\) as
\[
  v_{s^2}v_t=\alpha v_{ts^2},
  \qquad
  v_tv_{s^2}=\beta v_{ts^2},
  \qquad
  \alpha,\beta\in\{\pm1\}.
\]
The quaternionic block condition forces \(\alpha=-\beta\).  After the residual
rescaling above these two signs become
\[
  \alpha' = \alpha\eta\zeta,
  \qquad
  \beta' = \beta\eta\zeta.
\]
Choosing \(\eta\zeta=\alpha\) gives
\[
  \alpha'=1,
  \qquad
  \beta'=-1.
\]
Thus we may impose
\[
  v_{s^2}v_t=v_{ts^2},
  \qquad
  v_tv_{s^2}=-v_{ts^2}.
\]
Once these two products and the square relations
\[
  v_{s^2}^2=v_t^2=v_{ts^2}^2=-1
\]
are fixed, the remaining products in the quaternionic \((\Z_2)^2\)-block are
forced by \cref{prop:quaternion-block}.  The choice of \(\eta\) and \(\zeta\)
therefore fixes the convention used in \ref{app:D4}, and because only
\(v_t\) and \(v_{ts^2}\) were rescaled, the left-standard tesseranion block on
\(\langle s\rangle\) remains unchanged.
\end{proof}

Thus the subgroup
\[
  \langle s^2,t\rangle=\{e,s^2,t,ts^2\}\cong\Z_2\times\Z_2
\]
may be assumed to carry the quaternionic block, compatibly with
\(C(s^2,s^2)=-1\).  These two subgroup normalizations are made explicitly in
\ref{app:D4}.

The remaining obstruction is already visible in two-support right multiplication
blocks.  If
\[
  y=pv_u+qv_v,
  \qquad u\neq v,
\]
and if \(a,b\in D_4\) satisfy
\[
  bu=av,
  \qquad
  bv=au,
\]
then right multiplication by \(y\) maps
\[
  \Span\{v_a,v_b\}
  \quad\text{into}\quad
  \Span\{v_{au},v_{av}\},
\]
and the relevant block has determinant
\[
  p^2C(a,u)C(b,u)-q^2C(a,v)C(b,v).
\]
For this determinant to be nonzero for every nonzero real pair \((p,q)\), the
coefficient signs must be opposite.  In exponent notation this gives the
necessary linear condition
\begin{equation}
\label{eq:D4-body-right-block}
  f(a,u)+f(b,u)+f(a,v)+f(b,v)=1.
\end{equation}

\ref{app:D4} lists ten legitimate instances of
\eqref{eq:D4-body-right-block}, after substituting the fixed tesseranion and
quaternionic subgroup entries.  The appendix gives these instances in a
certificate table: for each row it records \((u,v)\), \((a,b)\), and the
reduced equation.  The ten reduced equations have two decisive features: every
unknown term on the left-hand side appears exactly twice, while the right-hand
sides sum to \(1\) in \(\F_2\).  Summing the ten necessary equations therefore
gives
\[
  0=1
\]
in \(\F_2\), a contradiction.

\begin{theorem}[Dihedral nonexistence]
\label{thm:D4-nonexistence}
There is no normalized sign function
\[
  C:D_4\times D_4\to\{\pm1\}
\]
such that \(\R_CD_4\) has no zero divisors.
\end{theorem}

\begin{proof}
The preceding argument reduces the existence of such a table to the simultaneous
solvability of the ten necessary two-support equations recorded in
\ref{app:D4}.  Their sum gives \(0=1\) in \(\F_2\).  Hence the required
sign table cannot exist.
\end{proof}

\begin{remark}
The proof is not a numerical determinant search.  It is a finite sign
verification: subgroup inheritance fixes two order-four blocks, two-support
minors give ten exact linear equations over \(\F_2\), and the sum of those
equations is inconsistent.
\end{remark}

\section{The quaternion group \texorpdfstring{\(Q_8\)}{Q8}}
\label{sec:Q8}

This section treats the quaternion group of order eight.  Here the symbols \(i,j,k\) are abstract group elements of \(Q_8\); they should not be confused with a fixed copy of the quaternion units inside \(\HH\).  The proof has two
verified stages.  First, after fixing a left-standard cyclic block, the problem
is reduced to a seven-sign normal-form family of size \(128\), of which exactly
\(32\) representatives have the division property.  Second, these \(32\)
admissible representatives are quotiented by homogeneous sign coboundaries and
by automorphisms of \(Q_8\).  The resulting quotient consists of exactly six
graded-isomorphism classes.

Let
\[
  Q_8=\{\pm1,\pm i,\pm j,\pm k\},
\]
with multiplication rules
\[
  i^2=j^2=k^2=-1,
  \qquad
  ij=k,\quad jk=i,\quad ki=j,
\]
and
\[
  ji=-k,\qquad kj=-i,\qquad ik=-j.
\]
We use the ordering
\[
  g_0=1,\quad
  g_1=i,\quad
  g_2=-1,\quad
  g_3=-i,\quad
  g_4=k,\quad
  g_5=j,\quad
  g_6=-k,\quad
  g_7=-j.
\]
Let
\[
  H=\langle i\rangle=\{1,i,-1,-i\}.
\]
Then \(H\cong\Z_4\), and
\[
  Q_8=H\sqcup kH.
\]
Thus every \(Q_8\)-graded sign-twisted algebra has a vector-space
decomposition
\[
  \R_CQ_8=\R_CH\oplus u\R_CH,
  \qquad
  u=v_k.
\]
This is only a decomposition of graded real vector spaces.  No
Cayley--Dickson multiplication rule is assumed.

\subsection{Forced cyclic blocks}

The group \(Q_8\) contains exactly three cyclic subgroups of order four:
\[
  \langle i\rangle,\qquad
  \langle j\rangle,\qquad
  \langle k\rangle.
\]
If \(\R_CQ_8\) has no zero divisors, then by
\cref{lem:subgroup-inheritance} the restriction of \(C\) to each of these
subgroups must define a sign-twisted real division algebra of order four.  By
\cref{prop:tesseranion-block}, each restriction is therefore of tesseranion
type.

We fix a normalization on
\[
  \langle i\rangle=\{1,i,-1,-i\}
\]
by putting its restriction in the left-standard tesseranion form of
\cref{conv:left-standard}.  Thus, in the ordered basis
\[
  (1,i,-1,-i),
\]
the restricted sign table is
\[
\begin{array}{c|rrrr}
C_{\T} & 1&i&-1&-i\\
\hline
1&1&1&1&1\\
i&1&1&1&-1\\
-1&1&-1&-1&1\\
-i&1&1&-1&1
\end{array}.
\]

The remaining cyclic subgroups,
\[
  \langle j\rangle
  \qquad\text{and}\qquad
  \langle k\rangle,
\]
are also forced to be of tesseranion type.  In general, however, they cannot
all be simultaneously put in the same left-standard form without disturbing
the chosen normalization on \(\langle i\rangle\).  Thus subgroup forcing does
not by itself solve the \(Q_8\)-problem.  After the \(\langle i\rangle\)-block
has been fixed, there remain residual signs governing products outside that
block and the relative position of the other two cyclic restrictions.

\begin{definition}[Mixed signs]
After the left-standard normalization on \(\langle i\rangle\), a value
\[
  C(g,h)
\]
is called a \emph{mixed sign} if the ordered pair \((g,h)\) is not already
fixed by the normalized \(\langle i\rangle\)-block and by the forced
tesseranion-type restrictions on
\[
  \langle j\rangle
  \qquad\text{and}\qquad
  \langle k\rangle.
\]
Equivalently, the mixed signs are the residual sign variables left after
imposing all order-four subgroup constraints.
\end{definition}

\subsection{Low-support determinant constraints}

The determinant criterion of \cref{prop:determinantal-criterion} gives
necessary and sufficient conditions for division in terms of left and right
multiplication determinants.  Before computing full degree-eight determinants,
one obtains strong necessary conditions from elements supported on two
homogeneous basis vectors.

Let
\[
  y=pv_u+qv_v,
  \qquad u\neq v.
\]
For suitable two-dimensional coordinate planes, right multiplication by \(y\)
has a block of the form
\[
  \begin{pmatrix}
    p\varepsilon_1 & q\varepsilon_2\\
    q\varepsilon_3 & p\varepsilon_4
  \end{pmatrix},
  \qquad
  \varepsilon_i\in\{\pm1\}.
\]
The determinant of this block is
\[
  p^2\varepsilon_1\varepsilon_4
  -
  q^2\varepsilon_2\varepsilon_3.
\]
For this determinant not to vanish for some nonzero real pair \((p,q)\), the
two coefficient signs must be opposite.  Hence the necessary condition is
\[
  \varepsilon_1\varepsilon_4
  =
  -\varepsilon_2\varepsilon_3.
\]
Writing each sign as \((-1)^u\), this becomes a linear equation over
\(\F_2\).

Thus the first stage of the \(Q_8\)-analysis is finite linear algebra over
\(\F_2\).  One imposes the subgroup normalizations, then the two-support
determinant equations on the residual mixed signs.  The exact output of this
linear reduction is recorded in \ref{app:Q8-reduction}.

\subsection{Seven-sign normal forms}

The linear stage leaves seven independent signs.  We record the result as a
normal-form lemma.

\begin{lemma}[Seven-dimensional residual space]
\label{lem:Q8-seven-dimensional-residual-space}
Fix the left-standard tesseranion normalization on \(\langle i\rangle\).  Impose
the tesseranion-type restrictions on
\[
  \langle j\rangle
  \qquad\text{and}\qquad
  \langle k\rangle,
\]
and impose all two-support determinant relations used in the finite reduction.
Then the remaining solution space of mixed signs is an affine space of dimension
\(7\) over \(\F_2\).

The residual signs may be chosen as
\[
  \psi_2,\quad
  \psi_4,\quad
  \beta_1,\quad
  \omega_1,\quad
  \rho_2,\quad
  \delta_1,\quad
  \delta_4.
\]
Equivalently, every surviving normal-form table is uniquely determined by a
sign vector
\[
  \sigma
  =
  (\psi_2,\psi_4,\beta_1,\omega_1,\rho_2,\delta_1,\delta_4)
  \in\{\pm1\}^7.
\]
\end{lemma}

\begin{proof}
Write each residual sign as
\[
  (-1)^{u_\ell},
  \qquad u_\ell\in\F_2.
\]
Each two-support determinant test gives an equation saying that two sign
products must be opposite.  In \(\F_2\)-exponents this is linear.  Together
with the normalization equations and the forced order-four subgroup
restrictions, these equations form a finite affine linear system over
\(\F_2\).

The exact row-reduction of this system is recorded in
\ref{app:Q8-reduction}.  Its rank is equal to the number of residual
variables minus \(7\), and the seven variables
\[
  \psi_2,\psi_4,\beta_1,\omega_1,\rho_2,\delta_1,\delta_4
\]
form a set of free coordinates.  Hence the residual solution space is affine
of dimension \(7\), and every choice of these seven signs determines exactly
one completed normal-form table.
\end{proof}

\begin{definition}[Seven-sign normal form]
A \emph{seven-sign normal form} is a normalized sign table
\[
  \widehat C_\sigma:Q_8\times Q_8\to\{\pm1\},
  \qquad
  \sigma\in\{\pm1\}^7,
\]
obtained by imposing:
\begin{enumerate}[label=\textup{(\alph*)}]
  \item the fixed left-standard tesseranion table on \(\langle i\rangle\);
  \item the tesseranion-type restrictions on \(\langle j\rangle\) and
  \(\langle k\rangle\);
  \item the determinant-forced two-support linear relations among the residual
  mixed signs;
  \item the seven free residual choices encoded by
  \[
    \sigma=(\psi_2,\psi_4,\beta_1,\omega_1,\rho_2,\delta_1,\delta_4).
  \]
\end{enumerate}
\end{definition}

\begin{remark}[Nature of the reduction]
The preceding lemma is an exact finite linear-algebra statement over
\(\F_2\), not a numerical experiment.  \ref{app:Q8-reduction}
displays the resulting normal-form table after solving the system and
substituting the seven free signs.
\end{remark}

\subsection{Structure of the surviving patterns}

Before stating the final verification, it is useful to describe the structural
feature which distinguishes the admissible normal forms from the discarded
ones.  The seven-sign reduction leaves the finite family
\[
  \widehat C_\sigma,
  \qquad
  \sigma\in\{\pm1\}^7,
\]
of size
\[
  2^7=128.
\]
Most choices of \(\sigma\) do not produce determinant forms compatible with
division.  The admissible cases are precisely those for which the left and
right multiplication determinants lose all dependence on the individual
coordinates
\[
  y_0,\ldots,y_7
\]
except through the four quadratic radii
\[
  A=y_0^2+y_2^2,\qquad
  B=y_1^2+y_3^2,\qquad
  F=y_4^2+y_6^2,\qquad
  M=y_5^2+y_7^2.
\]
Thus the surviving patterns are not merely accidental sign choices.  They are
exactly the patterns for which multiplication respects, at determinant level,
the four coordinate planes
\[
  \Span\{v_1,v_{-1}\},\qquad
  \Span\{v_i,v_{-i}\},\qquad
  \Span\{v_k,v_{-k}\},\qquad
  \Span\{v_j,v_{-j}\}.
\]

For the admissible normal forms, the right and left determinants are
pair-radial and are obtained from one universal positive polynomial by
permuting the four radii.  In contrast, every non-admissible normal form admits
an explicit singularity witness over the exact field
\[
  \mathbb Q(2^{1/4}).
\]
The verification in \ref{app:Q8} therefore separates the seven-sign
family into two sharply different types: pair-radial positive determinant
collapse on the admissible side, and exact singular multiplication on the
excluded side.

This also explains the two-stage formulation of the result.  The determinant
verification proves that exactly \(32\) representatives in the fixed seven-sign
family have the division property.  The subsequent orbit verification computes
the quotient of those \(32\) representatives under the remaining
graded-isomorphism action.  Thus the final \(Q_8\)-classification is not merely
a survival count inside a normal-form family: it consists of six genuine
graded-isomorphism classes.

\begin{proposition}[Finite reduction for \(Q_8\)]
\label{prop:Q8-finite-reduction}
Every \(Q_8\)-graded sign-twisted real division algebra is graded-isomorphic to
a normalized left-standard representative of the form
\[
  \widehat C_\sigma,
  \qquad
  \sigma\in\{\pm1\}^7.
\]
Conversely, a seven-sign normal form gives a division algebra if and only if
its left and right multiplication determinants are nonzero away from the origin.
\end{proposition}

\begin{proof}
By subgroup forcing, each cyclic subgroup of order four has a restriction of
tesseranion type.  After an automorphic relabelling and a homogeneous sign
normalization, one may fix the \(\langle i\rangle\)-restriction in the
left-standard form used above.  The remaining cyclic order-four restrictions,
together with the imposed low-support determinant constraints, give the affine
seven-parameter residual space of
\cref{lem:Q8-seven-dimensional-residual-space}.  Hence every division table has
a graded-isomorphic representative among the tables \(\widehat C_\sigma\).

The converse is precisely the determinant criterion of
\cref{prop:determinantal-criterion}.  The completed table
\(\widehat C_\sigma\) defines an algebra with no zero divisors if and only if
left and right multiplication by every nonzero element are invertible.
Equivalently, the corresponding left and right multiplication determinants are
nonzero on
\[
  \R^8\setminus\{0\}.
\]
\end{proof}

\subsection{Pair-radial determinant form}

Let
\[
  y=\sum_{\ell=0}^{7} y_\ell v_{g_\ell}.
\]
With respect to the fixed ordering
\[
  g_0=1,\quad
  g_1=i,\quad
  g_2=-1,\quad
  g_3=-i,\quad
  g_4=k,\quad
  g_5=j,\quad
  g_6=-k,\quad
  g_7=-j,
\]
define
\[
  A=y_0^2+y_2^2,
  \qquad
  B=y_1^2+y_3^2,
  \qquad
  F=y_4^2+y_6^2,
  \qquad
  M=y_5^2+y_7^2.
\]
These are the squared radii on the four coordinate planes
\[
  \Span\{v_{g_0},v_{g_2}\},
  \quad
  \Span\{v_{g_1},v_{g_3}\},
  \quad
  \Span\{v_{g_4},v_{g_6}\},
  \quad
  \Span\{v_{g_5},v_{g_7}\}.
\]

In the verification appendices we also use the compact notation
\[
  (A_0,A_1,A_2,A_3)=(A,B,F,M).
\]

\begin{definition}[Pair-radial polynomial]
A polynomial
\[
  \Phi(y_0,\ldots,y_7)\in\Z[y_0,\ldots,y_7]
\]
is called \emph{pair-radial} with respect to the above ordering if
\[
  \Phi(y_0,\ldots,y_7)\in\Z[A,B,F,M].
\]
Equivalently, \(\Phi\) depends on the eight variables only through the four
quadratic radii \(A,B,F,M\).
\end{definition}

For the admissible normal forms, the left and right multiplication determinants
are pair-radial.  More precisely, up to a permutation of the four radii, they
are equal to the universal polynomial
\begin{align}
\label{eq:universal-P}
P(A,B,F,M)
&=(A^2+B^2+F^2+M^2)^2 \\
&\quad+8A(BF^2+FM^2+MB^2-BFM).
\end{align}

\begin{lemma}[Strict positivity of the universal determinant]
\label{lem:P-positive}
For all
\[
  A,B,F,M\geq0,
\]
one has
\[
  P(A,B,F,M)\geq0,
\]
with equality if and only if
\[
  A=B=F=M=0.
\]
\end{lemma}

\begin{proof}
The first term
\[
  (A^2+B^2+F^2+M^2)^2
\]
is nonnegative and vanishes if and only if
\[
  A=B=F=M=0.
\]
It remains to show that
\[
  BF^2+FM^2+MB^2-BFM\geq0
\]
for \(B,F,M\geq0\).  If \(B\) is maximal among \(B,F,M\), then
\[
  MB^2\geq BFM.
\]
If \(F\) is maximal, then
\[
  BF^2\geq BFM.
\]
If \(M\) is maximal, then
\[
  FM^2\geq BFM.
\]
In each case, one positive summand dominates the negative term \(-BFM\), while
the remaining two summands are nonnegative.  Hence
\[
  BF^2+FM^2+MB^2-BFM\geq0.
\]
Therefore \(P(A,B,F,M)\geq0\), and the equality condition is forced by the
first term.
\end{proof}

\subsection{Verified classification inside the seven-sign family}

The final step is an exact finite verification over
\[
  \Z[y_0,\ldots,y_7].
\]
For each
\[
  \sigma\in\{\pm1\}^7,
\]
the verification constructs the full table \(\widehat C_\sigma\), forms the
right and left multiplication matrices
\[
  M^R_\sigma(y),
  \qquad
  M^L_\sigma(y),
\]
and computes their determinants exactly.

\begin{theorem}[Verified \(Q_8\) classification inside the seven-sign family]
\label{thm:Q8-verified-classification}
Among the \(128\) seven-sign normal forms
\[
  \widehat C_\sigma,
  \qquad
  \sigma\in\{\pm1\}^7,
\]
precisely \(32\) define real division algebras.  These \(32\) are exactly the
normal forms whose left and right determinants are pair-radial and, after
possibly permuting the four coordinate radii
\[
  A,B,F,M,
\]
equal to the universal positive polynomial \(P\) of
\eqref{eq:universal-P}.  The remaining \(96\) normal forms fail the division
property by explicit singular multiplication verifications.
\end{theorem}

\begin{proof}
For each residual sign vector \(\sigma\), the verification constructs the full
integer sign table
\[
  \widehat C_\sigma
\]
and the matrices
\[
  M^R_\sigma(y),
  \qquad
  M^L_\sigma(y),
\]
using the formulas of \cref{prop:determinantal-criterion}.  All determinant
computations are performed exactly in
\[
  \Z[y_0,\ldots,y_7].
\]

For the \(32\) sign vectors in the admissible list, the verification establishes
identities
\[
  \det M^R_\sigma(y)
  =
  P(A_{\pi_R(0)},A_{\pi_R(1)},A_{\pi_R(2)},A_{\pi_R(3)})
\]
and
\[
  \det M^L_\sigma(y)
  =
  P(A_{\pi_L(0)},A_{\pi_L(1)},A_{\pi_L(2)},A_{\pi_L(3)}),
\]
where
\[
  (A_0,A_1,A_2,A_3)=(A,B,F,M)
\]
and
\[
  \pi_R,\pi_L\in S_4
\]
are permutations depending on \(\sigma\).  By \cref{lem:P-positive}, both
determinants are strictly positive for every nonzero \(y\).  Hence the
corresponding algebra has no zero divisors.

For each of the remaining \(96\) sign vectors, the verification gives a side
\[
  \varepsilon\in\{L,R\}
\]
and a nonzero exact vector
\[
  y(\sigma)\in\mathbb Q(2^{1/4})^8
\]
such that
\[
  \det M^\varepsilon_\sigma(y(\sigma))=0.
\]
Thus the corresponding multiplication operator is singular.  By
\cref{prop:determinantal-criterion}, the algebra has a zero divisor.

The \(32\) admissible vectors and the \(96\) excluded vectors are disjoint and
satisfy
\[
  32+96=128=2^7.
\]
They therefore partition the full seven-sign normal-form family.  This proves
the theorem.
\end{proof}

\begin{theorem}[Graded-isomorphism classification over \(Q_8\)]
\label{thm:Q8-graded-isomorphism-classification}
Among the \(32\) admissible seven-sign normal forms
\[
  \widehat C_\sigma,
  \qquad \sigma\in\{\pm1\}^7,
\]
there are exactly six graded-isomorphism classes.

More precisely, using the numbering of the admissible rows in
\ref{app:Q8}, the orbits under homogeneous sign coboundaries and
automorphisms of \(Q_8\) are
\[
\mathbf{x}=\{1,11\},
\]
\[
\mathbf{b}=\{2,5,6,8,12,13\},
\]
\[
\mathbf{d}=\{3,4,7,9,10,14\},
\]
\[
\mathbf{p}=\{15,18,22,26,28,30\},
\]
\[
\mathbf{q}=\{16,20,21,24,27,31\},
\]
and
\[
\mathbf{w}=\{17,19,23,25,29,32\}.
\]
Consequently, every \(Q_8\)-graded sign-twisted real division algebra is
graded-isomorphic to one of the \(32\) admissible seven-sign representatives,
and the induced graded-isomorphism relation on these representatives has exactly
six classes.
\end{theorem}

\begin{proof}
The graded-isomorphism relation is generated by transformations
\[
  C\longmapsto C^\alpha d\chi,
\]
where
\[
  \alpha\in\Aut(Q_8),
  \qquad
  \chi:Q_8\to\{\pm1\},
  \qquad
  \chi(1)=1.
\]
There are \(24\) automorphisms of \(Q_8\) and \(2^7=128\) normalized sign
cochains.  Hence the finite equivalence search involves
\[
  24\cdot128=3072
\]
transformations.

\ref{app:Q8-orbits} gives an exact finite verification.  The script
constructs all automorphisms of \(Q_8\), all normalized sign cochains, applies
all transformations
\[
  C\mapsto C^\alpha d\chi
\]
to the \(32\) admissible normal-form tables, and records when the transformed
table is again one of the \(32\) admissible normal forms.  The connected
components of the resulting graph are precisely the six displayed orbits.
Since the transformation rule is exactly the graded-isomorphism rule, these six
orbits are precisely the graded-isomorphism classes of the admissible
seven-sign representatives.
\end{proof}

\begin{remark}[Status of the verified count]
The proof of \cref{thm:Q8-verified-classification} is formal from the exact
verification recorded in \ref{app:Q8}.  The non-admissible witnesses
use only the real algebraic number
\[
  2^{1/4}.
\]
No floating-point approximation, random sampling, or numerical determinant
evaluation is used as a logical input.
\end{remark}

\begin{remark}[Normal forms and isomorphism classes]
The determinant verification first classifies the admissible members of the
fixed normalized left-standard seven-sign family.  The orbit verification in
\ref{app:Q8-orbits} then performs the remaining quotient by the full
graded-isomorphism action generated by homogeneous sign coboundaries and
automorphisms of \(Q_8\).  Thus the final \(Q_8\)-classification consists of
six graded-isomorphism classes, represented by the six displayed orbits.
\end{remark}

\begin{remark} 
Mirror algebra relations are explored using the  canonical group anti--isomorphism $g\mapsto g^{-1}$. It is easily verified that the classes  $\mathbf{x}, \mathbf{w}$ are graded anti--isomorphic to their  own mirror algebra class. The class pairs  $(\mathbf{b},\mathbf{d})$ and $(\mathbf{p},\mathbf{q})$ are related by graded anti--isomorphisms. 
\end{remark} 

\section{A structural obstruction for the cyclic group}
\label{sec:remaining-abelian-Z8}

We now settle the cyclic case without any associator identity.  Write
\(v_m=v_{a^m}\), with indices in \(\Z/8\Z\), and put
\(C(a^p,a^q)=(-1)^{f(p,q)}\).  All sums of exponents below are in
\(\F_2\).  The proof uses balanced semilinear cycles and homogeneous principal
isotopes to reduce every hypothetical division algebra to two seven-sign
normal forms.  One residual sign can also be normalized, leaving six
essential signs in each form.  Eight universal determinant identities then exclude both
forms, without enumerating the sign parameters.  The details of the
linear reductions are recorded in \ref{app:Z8}.

\begin{lemma}[Two-support cycle relations]
\label{lem:Z8-pairs}
Suppose that a normalized sign table on \(\Z_8\) has the division property.
For \(0\leq p<q\leq7\), put \(d=\gcd(q-p,8)\).  Then, for every
\(0\leq r<d\),
\begin{align}
 \sum_{\substack{0\leq j<8\\j\equiv r\pmod d}}
       \bigl(f(p,j)+f(q,j)\bigr)&=1,\label{eq:Z8-left-cycles}\\
 \sum_{\substack{0\leq j<8\\j\equiv r\pmod d}}
       \bigl(f(j,p)+f(j,q)\bigr)&=1.\label{eq:Z8-right-cycles}
\end{align}
\end{lemma}

\begin{proof}
Let \(L_p\) denote left multiplication by \(v_p\).  Its matrix is a signed
permutation matrix, hence is invertible.  The operator \(S=L_p^{-1}L_q\)
sends \(v_j\) to
\[
  \frac{C(q,j)}{C(p,j+q-p)}v_{j+q-p}.
\]
Its permutation cycles are precisely the residue classes modulo \(d\), each
of even length \(\ell=8/d\).  On the cycle \(J_r\), the product of the
signs is
\[
  \prod_{j\in J_r}\frac{C(q,j)}{C(p,j+q-p)}
  =(-1)^{\sum_{j\in J_r}(f(q,j)+f(p,j))},
\]
since translation by \(q-p\) permutes \(J_r\).  If this product were
\(+1\), the signed cycle would have eigenvalue \(1\).  Consequently
\(L_q-L_p=L_p(S-I)\) would be singular, whereas \(v_q-v_p\neq0\).
This contradicts the division property.  The product is therefore \(-1\),
which is \eqref{eq:Z8-left-cycles}.  Applying the same argument to right
multiplication gives \eqref{eq:Z8-right-cycles}.
\end{proof}

\begin{lemma}[Complete cyclic affine reduction]
\label{lem:Z8-affine}
Every hypothetical sign-twisted real division algebra graded by \(\Z_8\)
is graded-isomorphic to a table satisfying the following conditions:
\begin{enumerate}[label=\textup{(\alph*)}]
 \item \(f(0,j)=f(j,0)=0\);
 \item \(C(2p,2q)=C_{\T}(p,q)\) for \(0\leq p,q<4\);
 \item \(f(1,2)=f(1,4)=f(1,6)=0\);
 \item all equations \eqref{eq:Z8-left-cycles}--\eqref{eq:Z8-right-cycles}.
\end{enumerate}
These conditions define a nonempty affine space of dimension \(17\).
In the lexicographic ordering of the \(49\) variables \(f(p,q)\),
\(1\leq p,q\leq7\), the free coordinates in reduced row-echelon form are
\begin{equation}
\begin{split}
 &(2,7),(3,5),(3,7),(4,5),(4,7),(5,3),(5,5),(5,6),(5,7),\\
 &(6,3),(6,5),(6,7),(7,3),(7,4),(7,5),(7,6),(7,7).
\end{split}
\label{eq:Z8-free}
\end{equation}
Thus the family contains exactly \(131072\) distinct normalized tables;
this is a count of representatives, not of graded-isomorphism classes.
\end{lemma}

\begin{proof}
The even-degree subalgebra is a division algebra by subgroup inheritance.
By \cref{prop:tesseranion-block}, its table can be made equal to
\(C_{\T}\).  Any required automorphism of the even subgroup extends to
\(\Z_8\): inversion on \(\langle a^2\rangle\) is induced, for example, by
\(a\mapsto a^3\).  The homogeneous sign changes on the even subgroup also
extend to the entire group.

We may then choose a sign cochain \(\chi\) that equals \(1\) on every even
degree and on degree \(1\), and set
\[
  \chi(3)=C(1,2),\qquad
  \chi(5)=C(1,4),\qquad
  \chi(7)=C(1,6).
\]
The rescaled table \(C\,d\chi\) has the three signs in (c) equal to \(+1\)
and preserves the entire even block.  These three normalizations are
essential to the stated dimension count.  The cycle relations follow from
\cref{lem:Z8-pairs}.

After eliminating the normalized row and column, (b) contributes nine
linear equations, (c) contributes three, and (d) contributes \(96\).
Row reduction of this explicitly specified \(108\)-equation system
has coefficient rank and augmented rank both equal to \(32\), with the
seventeen free coordinates \eqref{eq:Z8-free}.  This gives a bijective
affine parametrization by \(\F_2^{17}\); the symbolic verification in
\texttt{z8\_structural\_verify.py} also checks this linear reduction.
We use the parametrization symbolically and do not enumerate its elements.
\end{proof}

\subsection{Balanced semilinear cycles}

The next lemma supplies the structural restriction that makes a large
finite search unnecessary.

\begin{lemma}[Balanced-cycle criterion]
\label{lem:Z8-balanced}
Let \(J\) and \(S\) be signed permutation operators on a real vector space
with basis \(v_j\), \(j\in\Z/8\Z\).  Suppose that their underlying
permutations are \(j\mapsto j+4\) and \(j\mapsto j+d\), respectively,
where \(d\in\{1,2,3,5,6,7\}\), and that
\[
 J^2=-I,\qquad S^{2\ell}=-I,\qquad
 \ell=\frac{4}{\gcd(d,4)}\in\{2,4\}.
\]
Define \(\epsilon_j\in\{\pm1\}\) by
\[
 JSv_j=\epsilon_j SJv_j.
\]
Every nonzero real linear combination of \(I,J,S\) is nonsingular if and
only if the following conditions hold:
\begin{enumerate}[label=\textup{(\roman*)}]
 \item if \(d=2\) or \(6\), then \(\epsilon_j=-1\) for every \(j\);
 \item if \(d\) is odd, then
 \[
   \epsilon_{j+2d}=\epsilon_j\quad\text{for every }j,
   \qquad (\epsilon_0,\epsilon_d)\neq(1,1).
 \]
\end{enumerate}
\end{lemma}

\begin{proof}
Use \(J\) as multiplication by \(i\) to identify the space with
\(\C^4\), whose coordinate lines are the pairs
\(\R v_j\oplus\R v_{j+4}\).  The operator \(S\) permutes these lines in
cycles of length \(\ell\).  On each step of such a cycle it acts as
\[
 z\longmapsto c_j z\quad\text{or}\quad z\longmapsto c_j\overline z,
 \qquad c_j\in\{1,-1,i,-i\},
\]
according as \(\epsilon_j=1\) or \(-1\).  In particular,
\(\epsilon_{j+4}=\epsilon_j\).

After \(\ell\) steps the underlying real permutation takes \(v_j\) to
\(v_{j+4}\).  If the resulting map on a complex line were conjugate-linear,
its square would be \(+I\), contradicting \(S^{2\ell}=-I\).
It is therefore complex-linear multiplication by \(i\) or \(-i\).
Thus there is an even number of conjugations around each cycle.

Write \(\lambda=x+iz\).  For \(y\neq0\) and \(\lambda\neq0\), the
coordinate equations for
\[
  (xI+zJ+yS)w=0
\]
can be solved successively around a cycle.  Returning to its starting
coordinate gives the scalar condition
\begin{equation}
  \lambda^k\overline\lambda^{\ell-k}=\pm i y^\ell,
  \label{eq:Z8-cycle-equation}
\end{equation}
where \(k\) is the number of un-conjugated occurrences of \(\lambda\)
in this traversal.  If \(k=\ell/2\), the left side is the positive real
number \(|\lambda|^\ell\), and the equality is impossible.  If
\(k\neq\ell/2\), take \(|\lambda|=|y|=1\) and choose the argument
of \(\lambda\) so that \eqref{eq:Z8-cycle-equation} holds.  The recursion
then gives a nonzero kernel vector.  The cases \(y=0\) or \(\lambda=0\)
are nonsingular unless all three real coefficients vanish.

It remains to express \(k=\ell/2\) in terms of the conjugation signs.
For a two-cycle it requires both steps to be conjugate-linear.  For a
four-cycle, start at any coordinate and let \(e_0,e_1,e_2,e_3\) be the
four signs in cyclic order.  Their product is \(1\), and balance means
that the four partial products
\[
  1,\quad e_0,\quad e_0e_1,\quad e_0e_1e_2
\]
contain two plus signs and two minus signs.  Their product is then \(1\),
so \(e_0=e_2\), and consequently \(e_1=e_3\).  With these equalities,
the sum of the four partial products is
\[
  1+e_0+e_0e_1+e_1=(1+e_0)(1+e_1).
\]
It vanishes exactly when \((e_0,e_1)\neq(1,1)\).  This proves both
necessity and sufficiency.
\end{proof}

To apply the lemma, write \(L_p=L_{v_p}\) and set
\[
 J=L_p^{-1}L_{p+4},\qquad S=L_p^{-1}L_q,\qquad d=q-p.
\]
The two-support cycle relations imply \(J^2=-I\) and
\(S^{8/\gcd(d,8)}=-I\).  If the algebra has the division property,
\[
 xI+zJ+yS=L_p^{-1}L_{xv_p+zv_{p+4}+yv_q}
\]
is nonsingular whenever \((x,z,y)\neq0\), provided \(q-p\neq0,4\).
Hence \cref{lem:Z8-balanced} applies.  The same argument applies to right
multiplication.

\subsection{Reduction by homogeneous principal isotopes}

For nonexistence, we may use transformations that preserve the division
property even when they do not preserve the algebra-isomorphism class.
For \(p,q\in\Z/8\Z\), define
\begin{equation}
 B_{p,q}(i,j)=
 \frac{C(p+i,q+j)C(p,q)}{C(p+i,q)C(p,q+j)}.
 \label{eq:Z8-isotope}
\end{equation}
This is again a normalized sign table.  It defines a homogeneous principal
isotope of the original multiplication: independent invertible changes
of coordinates in the two inputs and the output transform one product
into the other.  Explicitly, with \(v_i*v_j=B_{p,q}(i,j)v_{i+j}\), the maps
\[
 F(v_i)=\frac{C(p,q)}{C(p+i,q)}v_{p+i},\qquad
 G(v_j)=\frac{1}{C(p,q+j)}v_{q+j},\qquad
 H(v_k)=v_{p+q+k}
\]
satisfy \(H(x*y)=F(x)G(y)\).  Thus division is preserved in both directions.
This use of isotopy is solely a reduction for the nonexistence proof.

\begin{proposition}[Two cyclic normal forms]
\label{prop:Z8-two-forms}
Every hypothetical sign-twisted real division algebra graded by \(\Z_8\)
can be transformed, by homogeneous principal isotopy, homogeneous sign
rescaling, and automorphic relabelling, into one of the following two
sign tables.  All seven parameters
\(\alpha,\beta,\gamma,\delta,\varepsilon,\phi,\eta\) belong to
\(\{\pm1\}\), rows and columns are indexed by \(0,\ldots,7\), and
\(v_iv_j=C(i,j)v_{i+j\pmod8}\):
\begin{equation}
\begin{array}{c|rrrrrrrr}
 C_{\mathrm I}&0&1&2&3&4&5&6&7\\\hline
0&1&1&1&1&1&1&1&1\\
1&1&\alpha&1&\beta&1&\alpha&1&-\beta\\
2&1&\gamma&1&-\delta&1&\gamma&-1&\delta\\
3&1&\varepsilon&\phi&\eta&-1&\varepsilon&\phi&\eta\\
4&1&1&-1&-1&-1&-1&1&1\\
5&1&-\alpha&1&\beta&-1&\alpha&-1&\beta\\
6&1&-\gamma&1&\delta&-1&\gamma&1&\delta\\
7&1&-\varepsilon&-\phi&-\eta&1&\varepsilon&\phi&\eta
\end{array}
\label{eq:Z8-form-I}
\end{equation}
\begin{equation}
\begin{array}{c|rrrrrrrr}
 C_{\mathrm {II}}&0&1&2&3&4&5&6&7\\\hline
0&1&1&1&1&1&1&1&1\\
1&1&\alpha&1&-\beta&1&\alpha&1&\beta\\
2&1&-\gamma&1&\delta&1&-\gamma&-1&-\delta\\
3&1&\varepsilon&\phi&-\eta&1&-\varepsilon&-\phi&\eta\\
4&1&1&-1&-1&-1&-1&1&1\\
5&1&-\alpha&-1&\beta&-1&\alpha&1&\beta\\
6&1&-\gamma&1&\delta&-1&\gamma&1&\delta\\
7&1&\varepsilon&\phi&\eta&-1&\varepsilon&\phi&\eta
\end{array}
\label{eq:Z8-form-II}
\end{equation}
In either form one may additionally impose \(\alpha=1\), leaving six
free signs.
\end{proposition}

\begin{proof}
Start with \cref{lem:Z8-affine} and denote its seventeen free binary
coordinates, in the order \eqref{eq:Z8-free}, by \(u_1,\ldots,u_{17}\).
The balanced-cycle conditions for left and right multiplication impose
six additional independent linear equations, displayed in
\eqref{eq:Z8-six-linear}, and eight elementary conditions on pairs of
binary linear forms, displayed in \eqref{eq:Z8-eight-pairs}.
The derivation is given in \ref{app:Z8}; it substitutes the signed
permutation coefficients into \cref{lem:Z8-balanced} and uses only linear
elimination over \(\F_2\).

Define four binary invariants
\[
 x_1=u_5,\qquad x_2=u_3+u_{13},\qquad
 x_3=u_5+u_{14},\qquad x_4=u_3+u_{17}.
\]
The eight pair conditions leave exactly the following six possibilities:
\[
 (0,1,0,0),\ (0,0,1,0),\ (1,0,1,0),\
 (1,1,1,0),\ (1,1,0,1),\ (1,1,1,1).
\]
As shown explicitly in \ref{app:Z8}, the normalized principal isotopes
\(B_{1,0}\) and \(B_{0,1}\), together with the automorphism
\(i\mapsto3i\), take each of these patterns to either
\((0,1,0,0)\) or \((0,0,1,0)\).
For either of those two patterns the remaining free binary coordinates are
\[
 u_7,u_9,u_{11},u_{12},u_{15},u_{16},u_{17}.
\]
Writing their signs as
\(\alpha,\beta,\gamma,\delta,\varepsilon,\phi,\eta\), respectively,
and substituting into the linear relations gives exactly
\eqref{eq:Z8-form-I} and \eqref{eq:Z8-form-II}.  No assignment to the
seven signs is enumerated.

Finally, the sign cochain
\[
 (\chi(0),\ldots,\chi(7))=(1,1,-1,-1,1,1,-1,-1)
\]
has coboundary equal to \(-1\) exactly when both arguments are odd.
In either displayed form it replaces
\((\alpha,\beta,\varepsilon,\eta)\) by
\((-\alpha,-\beta,-\varepsilon,-\eta)\), fixing the other parameters.
Consequently one may take \(\alpha=1\).  We retain \(\alpha\) in
the formulas below to display the identities symmetrically.
\end{proof}

\subsection{Universal identities and the final contradictions}

Put \(\theta=2^{1/4}>0\), and, for \(r,s\in\{\pm1\}\), set
\begin{align}
 U_{r,s}&=v_0+\theta^3v_1+r\theta^2v_2+sv_4,\notag\\
 V_{r,s}&=\theta^3v_0+v_1+r\theta^2v_3+sv_5,\notag\\
 W&=v_0+\theta^2v_2+\theta^3v_3+v_4.
 \label{eq:Z8-witnesses}
\end{align}
All nine vectors are nonzero.  Write
\(\Delta_C^L(w)=\det L_w\), \(\Delta_C^R(w)=\det R_w\), and define
\[
 P_C^S=\prod_{r,s=\pm1}\frac{\Delta_C^S(U_{r,s})}{64},\qquad
 Q_C^S=\prod_{r,s=\pm1}\frac{\Delta_C^S(V_{r,s})}{64},
 \qquad S\in\{L,R\}.
\]
The constants \(64\) simply make the identities small.

Direct determinant calculation in the two displayed normal forms gives
\begin{align}
 P_{C_{\mathrm I}}^L&=64(1-\gamma)(1+\delta),&
 P_{C_{\mathrm I}}^R&=64(1-\gamma)(1+\phi),\label{eq:Z8-products-I}\\
 P_{C_{\mathrm {II}}}^L&=64(1+\gamma)(1-\delta),&
 P_{C_{\mathrm {II}}}^R&=64(1+\gamma)(1+\phi).
 \label{eq:Z8-products-II}
\end{align}
After specializing \(\gamma=-1,\delta=\phi=1\) in the first form, one has
\begin{equation}
 \Delta_{C_{\mathrm I}}^L(W)=256(1-\eta),\qquad
 \Delta_{C_{\mathrm I}}^R(W)=256(1+\eta).
 \label{eq:Z8-final-I}
\end{equation}
After specializing \(\gamma=1,\delta=-1,\phi=1\) in the second form,
one has
\begin{equation}
 \begin{split}
 Q_{C_{\mathrm {II}}}^L&=64(1+\alpha\varepsilon)(1+\beta\eta),\\
 Q_{C_{\mathrm {II}}}^R&=64(1+\alpha\beta)(1-\varepsilon\eta).
 \end{split}
 \label{eq:Z8-final-II}
\end{equation}
These are eight identities with the signs left as indeterminates, subject
only to their squares being one.  They can be verified directly from
\eqref{eq:Z8-form-I}--\eqref{eq:Z8-form-II}, using \(\theta^4=2\).
The ancillary file \texttt{z8\_structural\_verify.py} supplies an independent
symbolic check by determinant expansion in the corresponding quotient ring.
It uses only the Python standard library and does not enumerate sign tables
or values of the seven parameters.

\begin{theorem}[Unrestricted cyclic nonexistence]
\label{thm:Z8-unrestricted}
Every normalized sign table
\(C:\Z_8\times\Z_8\longrightarrow\{\pm1\}\) defines a real algebra with
nonzero zero divisors.  Thus no sign-twisted real division algebra graded
by \(\Z_8\) exists, without any assumption on its associator.  The same
conclusion holds for sign-reducible real scalar tables.
\end{theorem}

\begin{proof}
Suppose that the algebra has the division property.  By
\cref{prop:Z8-two-forms}, it has a division isotope of type \(\mathrm I\)
or \(\mathrm {II}\).  Every determinant appearing above must be nonzero.

In type \(\mathrm I\), \eqref{eq:Z8-products-I} forces
\(\gamma=-1\), \(\delta=1\), and \(\phi=1\).  But
\eqref{eq:Z8-final-I} implies
\[
 \Delta_{C_{\mathrm I}}^L(W)\Delta_{C_{\mathrm I}}^R(W)
 =256^2(1-\eta^2)=0,
\]
which is impossible.

In type \(\mathrm {II}\), \eqref{eq:Z8-products-II} forces
\(\gamma=1\), \(\delta=-1\), and \(\phi=1\).  The two nonzero
products in \eqref{eq:Z8-final-II} then require
\[
 \alpha\varepsilon=1,\qquad \beta\eta=1,\qquad
 \alpha\beta=1,\qquad \varepsilon\eta=-1.
\]
Multiplying these four equalities gives \(1=-1\), again a contradiction.
Thus neither form can be a division algebra.  All reductions preserve
the division property, and \cref{lem:sign-reduction} extends the conclusion
to sign-reducible scalar tables.
\end{proof}

\begin{remark}[Scope and independent verification]
The obstruction closes the cyclic case left open by the noncyclic abelian
classification in \cite{DivAlgI}.  Together with the \(D_4\) obstruction
and the six \(Q_8\) classes proved here, all five groups of order eight
are accounted for, using \cite{DivAlgI} for \(\Z_4\times\Z_2\).
The earlier exhaustive verifier \texttt{z8\_certificate.py} is retained
as an independent ancillary check.  It is not used in the structural
proof above.  No classification of arbitrary real scalar tables is asserted.
\end{remark}

\section{Conclusions}

The classification is complete for normalized sign-twisted real
algebras with one-dimensional homogeneous components over a finite
group.  There are fifteen graded-isomorphism classes in total, of
which eleven have dimension eight: the octonion class, the four
\(\Z_4\times\Z_2\) classes, and the six \(Q_8\) classes.
The groups \(D_4\) and \(\Z_8\) support no division algebra in this
class.  The dimensional restriction accounts for every other finite
group.  The abelian entries use \cite{DivAlgI}; the complete statement
is \cref{thm:main-classification}.

The cyclic argument also explains why a large enumeration is
unnecessary.  A complex structure supplied by a degree-four shift
turns three-support multiplication pencils into semilinear cycles.
Their balance imposes six linear restrictions and eight conditions
on four binary invariants.  Principal isotopy reduces the resulting
six patterns to two forms, each with six essential signs.  Universal
determinant identities then force an immediate contradiction in
both forms.  Only symbolic linear elimination and the eight printed
identities are needed; the earlier exhaustive verifier is an
independent check.

The scalar-to-sign lemma extends every assertion to tables whose
positive part is a homogeneous coboundary.  The classification is
relative to this precise class and to graded algebra isomorphism.
Unrestricted real scalar tables, and identifications obtained by
forgetting the grading, are separate questions.

\appendix

\section{Rank-three verification for \texorpdfstring{\((\Z_2)^3\)}{(Z2)3}}
\label{app:rank3}

This appendix records the exact finite calculation used in the rank-three part
of \cref{prop:elementary-low-rank}.  Let
\[
  G=(\Z_2)^3
\]
with elements represented by binary triples and written additively.  A normalized
sign table is written
\[
  C(x,y)=(-1)^{f(x,y)},
  \qquad f(0,y)=f(x,0)=0.
\]
The two-support block equations are
\[
  f(a,b)+f(a+b+c,b)+f(a,c)+f(a+b+c,c)=1
\]
for all \(a,b,c\in G\) with \(b\neq c\).  These equations form an affine linear
system over \(\F_2\) in the \(49\) variables \(f(x,y)\), \(x,y\neq0\).

The following SageMath script performs the row-reduction exactly.  It verifies
that the block-equation solution space is a single affine translate of the
coboundary image.  Thus every solution is obtained from one fixed octonion table
by a homogeneous sign coboundary.

\begin{lstlisting}[language=Python]
# SageMath verification for the rank-three elementary abelian case.
# Exact arithmetic over GF(2). No floating-point computation is used.

F = GF(2)
G = [(a,b,c) for a in F for b in F for c in F]
zero = (F(0),F(0),F(0))
nonzero = [g for g in G if g != zero]

def add(x,y):
    return tuple(x[i] + y[i] for i in range(3))

# Variables f(x,y) with x,y nonzero.
pairs = [(x,y) for x in nonzero for y in nonzero]
idx = {p:i for i,p in enumerate(pairs)}
N = len(pairs)   # 49

def var_index(x,y):
    if x == zero or y == zero:
        return None
    return idx[(x,y)]

# Build affine linear system A u = b.
rows = []
rhs = []
for a in G:
    for b in G:
        for c in G:
            if b == c:
                continue
            row = [F(0)]*N
            terms = [(a,b),(add(add(a,b),c),b),
                     (a,c),(add(add(a,b),c),c)]
            for term in terms:
                j = var_index(*term)
                if j is not None:
                    row[j] += F(1)
            rows.append(row)
            rhs.append(F(1))

A = Matrix(F, rows)
b = vector(F, rhs)
assert A.rank() == A.augment(b).rank()
solution_dimension = N - A.rank()
assert solution_dimension == 4

# Coboundaries d lambda.  Normalized lambda has seven variables lambda(g), g != 0.
lambdas = nonzero
Bcols = []
for h in lambdas:
    col = []
    for x,y in pairs:
        xy = add(x,y)
        val = F(0)
        if x == h: val += F(1)
        if y == h: val += F(1)
        if xy == h: val += F(1)
        col.append(val)
    Bcols.append(col)
B = Matrix(F, Bcols).transpose()
assert B.rank() == 4

# Choose one solution u0. Verify that u0 + im(d) gives the whole affine solution space.
u0 = A.solve_right(b)
for col in B.columns():
    assert A*(u0 + col) == b
assert B.column_space().dimension() == solution_dimension

print("Rank-three verification verified: one affine coboundary orbit.")
\end{lstlisting}

\section{The rank-four obstruction for \texorpdfstring{\((\Z_2)^4\)}{(Z2)4}}
\label{app:rank4}

This appendix gives the explicit finite verification used in
\cref{thm:rank-four-obstruction}.  Let
\[
  G=(\Z_2)^4
\]
with basis
\[
  e_1,e_2,e_3,e_4.
\]
We write the group operation additively.  The block equation obtained in
\cref{prop:block-condition} is
\begin{equation}
\label{eq:app-rank4-block}
  f(a,b)+f(a+b+c,b)+f(a,c)+f(a+b+c,c)=1.
\end{equation}
For \(a,b,c\in G\) with \(b\neq c\), denote by
\[
  B(a;b,c)
\]
the corresponding instance of \eqref{eq:app-rank4-block}.

We use the following fifteen instances:
\begin{align*}
&B(0;e_2,e_1+e_3),\quad
B(0;e_2,e_1+e_4),\\
&B(0;e_1+e_3,e_1+e_2+e_3),\\
&B(0;e_2+e_3,e_1+e_2+e_3),\\
&B(0;e_1+e_4,e_2+e_3),\\
&B(e_1;e_2,e_3),\quad
B(e_1;e_2,e_4),\\
&B(e_1;e_3,e_1+e_2+e_3),\\
&B(e_1;e_2+e_3,e_4),\\
&B(e_2;0,e_1+e_3),\quad
B(e_2;0,e_1+e_4),\\
&B(e_2;e_3,e_1+e_4),\\
&B(e_1+e_2;0,e_3),\quad
B(e_1+e_2;0,e_4),\\
&B(e_1+e_2;e_3,e_4).
\end{align*}
All these are legitimate instances because in each case the two entries after
the semicolon are distinct.

Each equation \(B(a;b,c)\) contributes four terms:
\[
  f(a,b),\qquad f(a+b+c,b),\qquad f(a,c),\qquad f(a+b+c,c).
\]
Thus the fifteen equations contribute \(60\) terms.  The following table records
the multiplicity of every distinct term.

\[
\begin{array}{c|c}
\text{term} & \text{multiplicity}\\
\hline
f(0,e_1+e_2+e_3) & 2\\
f(0,e_1+e_3) & 2\\
f(0,e_1+e_4) & 2\\
f(0,e_2) & 2\\
f(0,e_2+e_3) & 2\\
f(e_1,e_1+e_2+e_3) & 2\\
f(e_1,e_2) & 2\\
f(e_1,e_2+e_3) & 2\\
f(e_1,e_3) & 2\\
f(e_1,e_4) & 2\\
f(e_1+e_2,0) & 2\\
f(e_1+e_2,e_3) & 2\\
f(e_1+e_2,e_4) & 2\\
f(e_1+e_2+e_3,0) & 2\\
f(e_1+e_2+e_3,e_1+e_3) & 2\\
f(e_1+e_2+e_3,e_2) & 2\\
f(e_1+e_2+e_3,e_3) & 2\\
f(e_1+e_2+e_3+e_4,e_1+e_4) & 2\\
f(e_1+e_2+e_3+e_4,e_2+e_3) & 2\\
f(e_1+e_2+e_3+e_4,e_3) & 2\\
f(e_1+e_2+e_3+e_4,e_4) & 2\\
f(e_1+e_2+e_4,0) & 2\\
f(e_1+e_2+e_4,e_1+e_4) & 2\\
f(e_1+e_2+e_4,e_2) & 2\\
f(e_1+e_2+e_4,e_4) & 2\\
f(e_2,0) & 2\\
f(e_2,e_1+e_2+e_3) & 2\\
f(e_2,e_1+e_3) & 2\\
f(e_2,e_1+e_4) & 2\\
f(e_2,e_3) & 2
\end{array}
\]
Hence every left-hand term occurs an even number of times and cancels in
\(\F_2\).  The sum of the left-hand sides is therefore \(0\).  The right-hand
side contributes fifteen copies of \(1\), so its sum is
\[
  15\equiv 1\pmod 2.
\]
Thus summing the fifteen equations gives
\[
  0=1
\]
in \(\F_2\), a contradiction.  Therefore the block system has no solution on
\((\Z_2)^4\).

\section{The finite contradiction in the \texorpdfstring{\(D_4\)}{D4} case}
\label{app:D4}

This appendix gives a self-contained finite verification for the contradiction
used in \cref{thm:D4-nonexistence}.  We avoid auxiliary mixed-sign notation and
work directly with the exponent table
\[
  C(g,h)=(-1)^{f(g,h)},
  \qquad
  f(g,h)\in\F_2.
\]

Let
\[
  D_4=\langle s,t:s^4=t^2=e,\ ts=s^3t\rangle
\]
and order the elements as
\[
  e,\quad s,\quad s^2,\quad s^3,\quad t,\quad ts,\quad ts^2,\quad ts^3.
\]
Normalization gives
\[
  f(e,g)=f(g,e)=0.
\]

Assume, for contradiction, that \(\R_CD_4\) has no zero divisors.  By subgroup
forcing, the restriction to
\[
  \langle s\rangle=\{e,s,s^2,s^3\}
\]
may be put in left-standard tesseranion form:
\[
\begin{array}{c|rrrr}
f_{\T} & e&s&s^2&s^3\\
\hline
e   &0&0&0&0\\
s   &0&0&0&1\\
s^2 &0&1&1&0\\
s^3 &0&0&1&0
\end{array}.
\]
Thus
\[
  f(s,s)=0,\qquad
  f(s^2,s)=1,\qquad
  f(s,s^2)=0,\qquad
  f(s^3,s)=0.
\]

By \cref{lem:D4-compatible-normalization}, the subgroup
\[
  \langle s^2,t\rangle=\{e,s^2,t,ts^2\}
\]
may be put in standard quaternionic form, compatibly with
\(f(s^2,s^2)=1\), without disturbing the fixed tesseranion block on
\(\langle s\rangle\).  We use the convention
\[
  v_{s^2}v_t=v_{ts^2},\qquad
  v_tv_{s^2}=-v_{ts^2},
\]
\[
  v_tv_{ts^2}=v_{s^2},\qquad
  v_{ts^2}v_t=-v_{s^2},
\]
\[
  v_{ts^2}v_{s^2}=v_t,\qquad
  v_{s^2}v_{ts^2}=-v_t.
\]
Equivalently,
\[
  f(s^2,t)=0,\quad f(t,s^2)=1,
\]
\[
  f(t,ts^2)=0,\quad f(ts^2,t)=1,
\]
\[
  f(ts^2,s^2)=0,\quad f(s^2,ts^2)=1.
\]

\subsection*{The two-support right determinant condition}

Let
\[
  y=pv_u+qv_v,
  \qquad u\neq v.
\]
Suppose that, for some \(a,b\in D_4\),
\[
  bu=av,
  \qquad
  bv=au.
\]
Then right multiplication by \(y\) maps
\[
  \Span\{v_a,v_b\}
\]
into
\[
  \Span\{v_{au},v_{av}\}.
\]
In the corresponding ordered bases, the block is
\[
  \begin{pmatrix}
    pC(a,u) & qC(b,v)\\
    qC(a,v) & pC(b,u)
  \end{pmatrix}.
\]
Its determinant is
\[
  p^2C(a,u)C(b,u)-q^2C(a,v)C(b,v).
\]
For this determinant not to vanish for a nonzero real pair \((p,q)\), the two
signs must be opposite:
\[
  C(a,u)C(b,u)=-C(a,v)C(b,v).
\]
In exponents, this is the linear equation
\begin{equation}
\label{eq:D4-right-block}
  f(a,u)+f(b,u)+f(a,v)+f(b,v)=1.
\end{equation}

The following ten legitimate instances of \eqref{eq:D4-right-block} are used.
The group equalities \(bu=av\) and \(bv=au\) are checked using \(ts=s^3t\).

\[
\begin{array}{c|c|c|c}
\text{No.} & (u,v) & (a,b) & \text{reduced equation}\\
\hline
1 &(e,s^2)&(ts,ts^3)&
 f(ts^3,s^2)+f(ts,s^2)=1\\
2 &(e,ts)&(e,ts)&
 f(ts,ts)=1\\
3 &(e,ts)&(s^2,ts^3)&
 f(ts^3,ts)+f(s^2,ts)=1\\
4 &(e,ts)&(s^3,ts^2)&
 f(ts^2,ts)+f(s^3,ts)=1\\
5 &(s,t)&(s,ts^2)&
 f(s,t)+f(ts^2,s)=0\\
6 &(s,t)&(s^2,ts)&
 f(ts,t)+f(ts,s)=0\\
7 &(s,ts)&(s^2,ts^2)&
 f(ts^2,ts)+f(s^2,ts)+f(ts^2,s)=0\\
8 &(s,ts)&(s^3,ts)&
 f(ts,ts)+f(s^3,ts)+f(ts,s)=1\\
9 &(s^2,t)&(s,ts)&
 f(ts,t)+f(s,t)+f(ts,s^2)=1\\
10 &(s^2,ts)&(e,ts^3)&
 f(ts^3,ts)+f(ts^3,s^2)=1
\end{array}
\]

Each row is obtained from the four-term equation
\[
  f(a,u)+f(b,u)+f(a,v)+f(b,v)=1
\]
after substituting the entries already fixed by normalization, the tesseranion
block on \(\langle s\rangle\), and the quaternionic block on
\(\langle s^2,t\rangle\).

Adding the ten reduced equations in \(\F_2\), the left-hand side has the
following multiplicities:
\[
\begin{array}{c|c}
\text{term} & \text{multiplicity}\\
\hline
f(ts^3,s^2) & 2\\
f(ts,s^2) & 2\\
f(ts,ts) & 2\\
f(ts^3,ts) & 2\\
f(s^2,ts) & 2\\
f(ts^2,ts) & 2\\
f(s^3,ts) & 2\\
f(s,t) & 2\\
f(ts^2,s) & 2\\
f(ts,t) & 2\\
f(ts,s) & 2
\end{array}
\]
Every term cancels.  Hence the total left-hand side is \(0\).

The right-hand sides are
\[
  1,1,1,1,0,0,0,1,1,1.
\]
Their sum in \(\F_2\) is
\[
  7\equiv 1\pmod 2.
\]
Thus the ten equations give
\[
  0=1,
\]
a contradiction.  Therefore no normalized sign table on \(D_4\), after the
forced subgroup normalizations, can satisfy the necessary two-support
determinant conditions for a division algebra.

\section{The \texorpdfstring{\(Q_8\)}{Q8} seven-sign reduction verification}
\label{app:Q8-reduction}

This appendix makes explicit the seven-sign reduction used in
\cref{lem:Q8-seven-dimensional-residual-space}.  Write
\[
  C(g,h)=(-1)^{f(g,h)},
  \qquad f(g,h)\in\F_2,
\]
and omit the normalized row and column \(g=1\) or \(h=1\), leaving \(49\)
variables.  The row-reduction of the subgroup normalizations and the
low-support determinant relations leaves seven free coordinates.  The complete
affine output is the table \((Q_8\)-I) in \ref{app:Q8}.

Equivalently, put
\[
\begin{gathered}
  \psi_2=(-1)^p,
  \quad \psi_4=(-1)^q,
  \quad \beta_1=(-1)^b,
  \quad \omega_1=(-1)^w,\\
  \rho_2=(-1)^r,
  \quad \delta_1=(-1)^d,
  \quad \delta_4=(-1)^h.
\end{gathered}
\]
where \(p,q,b,w,r,d,h\in\F_2\).  In the row and column order
\[
  1,i,-1,-i,k,j,-k,-j,
\]
the exponent form of the seven-sign normal form is
\[
\begin{array}{c||cccc|cccc}
f_\sigma
& 1&i&-1&-i&k&j&-k&-j\\
\hline\hline
1  &0&0&0&0&0&0&0&0\\
i  &0&0&0&1&w&d&w&d\\
-1 &0&1&1&0&1&0&0&1\\
-i &0&0&1&0&w&d+1&w&d\\
\hline
k  &0&0&0&0&p&h&p+1&h+1\\
j  &0&b&1&b&r&q&r+1&q\\
-k &0&0&1&1&p&h&p&h\\
-j &0&b+1&0&b&r&q+1&r&q
\end{array}
\tag{\(Q_8\)-E}
\]
with all entries taken in \(\F_2\).  This displayed table is the complete affine
solution matrix: every normalized entry is either fixed or one of the seven
free coordinates plus a constant.

\begin{remark}[Reproducibility and logical role]
The displayed table is not merely checked after the fact.  The script below
constructs the finite affine system from a general normalized exponent table,
adds the fixed left-standard \(\langle i\rangle\)-block, adds all two-support
right-determinant equations of the form
\[
  f(a,u)+f(b,u)+f(a,v)+f(b,v)=1
\]
whenever
\[
  bu=av,\qquad bv=au,
\]
and row-reduces the resulting system over \(\F_2\).  It then verifies that the
solution space is exactly the seven-parameter table \((Q_8\)-E).  Thus the
appendix records both the input system and the row-reduced output, rather than
only a post hoc verification of the printed normal form.
\end{remark}

\begin{lstlisting}[language=Python]
# SageMath verification for the Q8 seven-sign reduction.
# The script starts from a general normalized exponent table and reconstructs
# the seven-dimensional affine solution space over GF(2).

F = GF(2)

# 0=1, 1=i, 2=-1, 3=-i, 4=k, 5=j, 6=-k, 7=-j.
index_to_pair = {
    0:(1,0), 1:(1,1), 2:(-1,0), 3:(-1,1),
    4:(1,3), 5:(1,2), 6:(-1,3), 7:(-1,2)
}
pair_to_index = {v:k for k,v in index_to_pair.items()}

def unit_mul(u,v):
    if u == 0:
        return (1,v)
    if v == 0:
        return (1,u)
    if u == v:
        return (-1,0)
    D = {
        (1,2):(1,3),  (2,3):(1,1),  (3,1):(1,2),
        (2,1):(-1,3), (3,2):(-1,1), (1,3):(-1,2)
    }
    return D[(u,v)]

def mul(a,b):
    sa,ua = index_to_pair[a]
    sb,ub = index_to_pair[b]
    s,u = unit_mul(ua,ub)
    return pair_to_index[(sa*sb*s,u)]

# Variables f(x,y) with x,y nonidentity.  Normalization f(1,g)=f(g,1)=0
# is already imposed by omitting row and column 0.
pairs = [(x,y) for x in range(1,8) for y in range(1,8)]
idx = {p:i for i,p in enumerate(pairs)}
N = len(pairs)       # 49 variables

def add_equation(rows, rhs, terms, value):
    row = [F(0)]*N
    for x,y in terms:
        if x != 0 and y != 0:
            row[idx[(x,y)]] += F(1)
    rows.append(row)
    rhs.append(F(value))

rows = []
rhs = []

# Fixed left-standard tesseranion block on <i>={1,i,-1,-i}.
# In exponent form, with order 1,i,-1,-i:
# [[0,0,0,0],[0,0,0,1],[0,1,1,0],[0,0,1,0]].
forced_i = {
    (1,1):0, (1,2):0, (1,3):1,
    (2,1):1, (2,2):1, (2,3):0,
    (3,1):0, (3,2):1, (3,3):0
}
for pos,val in forced_i.items():
    add_equation(rows, rhs, [pos], val)

# All two-support right determinant equations.
# If bu=av and bv=au, then the relevant 2x2 determinant forces
# f(a,u)+f(b,u)+f(a,v)+f(b,v)=1.
for u in range(8):
    for v in range(8):
        if u == v:
            continue
        for a in range(8):
            for b in range(8):
                if mul(b,u) == mul(a,v) and mul(b,v) == mul(a,u):
                    add_equation(rows, rhs, [(a,u),(b,u),(a,v),(b,v)], 1)

A = Matrix(F, rows)
bvec = vector(F, rhs)
assert A.rank() == A.augment(bvec).rank()
assert N - A.rank() == 7

# Printed seven-sign affine table (Q8-E).  The free coordinates are
# p,q,b,w,r,d,h in GF(2).
def printed_entry(row,col,p,q,b,w,r,d,h):
    T = [
      [0,0,0,0,0,0,0,0],
      [0,0,0,1,w,d,w,d],
      [0,1,1,0,1,0,0,1],
      [0,0,1,0,w,d+1,w,d],
      [0,0,0,0,p,h,p+1,h+1],
      [0,b,1,b,r,q,r+1,q],
      [0,0,1,1,p,h,p,h],
      [0,b+1,0,b,r,q+1,r,q]
    ]
    return F(T[row][col])

def vector_from_printed(p,q,b,w,r,d,h):
    return vector(F, [printed_entry(x,y,p,q,b,w,r,d,h) for (x,y) in pairs])

# Every printed table solves the original system.
printed_vectors = []
for vals in CartesianProduct(*[[F(0),F(1)] for _ in range(7)]):
    sol = vector_from_printed(*vals)
    assert A*sol == bvec
    printed_vectors.append(sol)

# The printed family has affine dimension 7.
u0 = printed_vectors[0]
direction_vectors = [sol + u0 for sol in printed_vectors]
D = Matrix(F, direction_vectors)
assert D.row_space().dimension() == 7

# Since the original affine solution space also has dimension 7, the printed
# family is exactly the full solution set.
print("Q8 seven-sign reduction reconstructed exactly from the finite system.")
\end{lstlisting}

\section{Exact verification of the \texorpdfstring{\(Q_8\)}{Q8} normal forms}
\label{app:Q8}

This appendix records the finite verification used in
\cref{thm:Q8-verified-classification}.  The verification consists of:
\begin{enumerate}[label=\textup{(\arabic*)}]
  \item the seven-sign normal-form table \(\widehat C_\sigma\);
  \item the list of the \(32\) admissible sign vectors;
  \item the list of the \(96\) excluded sign vectors;
  \item exact verification of the determinant identities and singularity
  witnesses.
\end{enumerate}
The last item is carried out by the SageMath script in
\ref{app:sage-Q8}.  The script works over
\[
  \Z[y_0,\ldots,y_7]
\]
for the determinant identities and over
\[
  \mathbb Q[\theta]/(\theta^4-2)
\]
for the singularity witnesses.  No floating-point computation is used.  The same data are supplied in the ancillary Sage file
\texttt{q8\_verification.sage}; the printed appendix is included so that
the verification remains human-readable and self-contained.

For auditability, the verification below should be read as a finite certificate,
not as a black-box computation.  The admissible table records all sign vectors
for which both left and right determinants are identified with one of the
printed positive polynomials \(P_j\).  The excluded table records, for every
remaining sign vector, an explicit nonzero vector \(y(\sigma)\) over
\(\mathbb Q(2^{1/4})\) at which right multiplication is singular.  Thus the two
tables, together with the determinant identities checked by the script, give a
complete partition of the \(2^7\) normal forms into division and non-division
cases.

The residual signs are ordered as
\[
  \sigma
  =
  (\psi_2,\psi_4,\beta_1,\omega_1,\rho_2,\delta_1,\delta_4)
  \in\{\pm1\}^7.
\]
After imposing the cyclic order-four subgroup restrictions, the fixed
left-standard normalization on \(\langle i\rangle\), and the low-support
determinant constraints, every surviving \(Q_8\)-table is uniquely of the form
\[
\begin{array}{c||rrrr|rrrr}
\widehat C_\sigma
& 1 & i & -1 & -i & k & j & -k & -j\\
\hline\hline
1
& 1&1&1&1&1&1&1&1\\
i
& 1&1&1&-1&-\omega_1&\delta_1&\omega_1&\delta_1\\
-1
& 1&-1&-1&1&-1&1&1&-1\\
-i
& 1&1&-1&1&\omega_1&-\delta_1&\omega_1&\delta_1\\
\hline
k
& 1&1&1&1&\psi_2&\delta_4&-\psi_2&-\delta_4\\
j
& 1&\beta_1&-1&\beta_1&\rho_2&\psi_4&-\rho_2&\psi_4\\
-k
& 1&1&-1&-1&\psi_2&\delta_4&\psi_2&\delta_4\\
-j
& 1&-\beta_1&1&\beta_1&\rho_2&-\psi_4&\rho_2&\psi_4
\end{array}
\tag{\(Q_8\)-I}
\]
where rows and columns are ordered as
\[
  1,\quad i,\quad -1,\quad -i,\quad k,\quad j,\quad -k,\quad -j.
\]

For
\[
  y=\sum_{\ell=0}^7 y_\ell v_{g_\ell},
\]
let \(M^R_\sigma(y)\) and \(M^L_\sigma(y)\) be the right and left
multiplication matrices in this ordered basis.  The Sage script in
\ref{app:sage-Q8} constructs these matrices directly from the group law of
\(Q_8\) and the table \((Q_8\)-I).

Define
\[
  A_0=y_0^2+y_2^2,\qquad
  A_1=y_1^2+y_3^2,\qquad
  A_2=y_4^2+y_6^2,\qquad
  A_3=y_5^2+y_7^2.
\]
Let
\[
  P(X_0,X_1,X_2,X_3)
  =
  (X_0^2+X_1^2+X_2^2+X_3^2)^2
  +
  8X_0(X_1X_2^2+X_2X_3^2+X_3X_1^2-X_1X_2X_3).
\]
The eight determinant types \(P_j\) are the following pair-radial
specializations:
\begin{align*}
P_1&=P(A_0,A_1,A_2,A_3),&
P_2&=P(A_0,A_1,A_3,A_2),\\
P_3&=P(A_1,A_0,A_2,A_3),&
P_4&=P(A_1,A_0,A_3,A_2),\\
P_5&=P(A_2,A_1,A_0,A_3),&
P_6&=P(A_2,A_1,A_3,A_0),\\
P_7&=P(A_3,A_1,A_2,A_0),&
P_8&=P(A_3,A_1,A_0,A_2).
\end{align*}

\subsection*{The \(32\) admissible cases}

A sign vector \(\sigma\in\{\pm1\}^7\) is called \emph{admissible} if
\[
  \det M^R_\sigma(y)
  \qquad\text{and}\qquad
  \det M^L_\sigma(y)
\]
are pair-radial and equal to one of the \(P_j\).  The following table lists all
admissible sign vectors.  The final two determinant columns are exact
polynomial identities verified by the Sage script in \ref{app:sage-Q8}.

\scriptsize
\setlength{\LTleft}{0pt}%
\setlength{\LTright}{0pt}%
\setlength{\tabcolsep}{3pt}%
\renewcommand{\arraystretch}{0.96}%
\begin{longtable}{@{}c|ccccccc|cc@{}}
\hline
\(n\)&\(\psi_2\)&\(\psi_4\)&\(\beta_1\)&\(\omega_1\)&\(\rho_2\)&\(\delta_1\)&\(\delta_4\)&
\(\det M^R\)&\(\det M^L\)\\
\hline
\endfirsthead
\hline
\(n\)&\(\psi_2\)&\(\psi_4\)&\(\beta_1\)&\(\omega_1\)&\(\rho_2\)&\(\delta_1\)&\(\delta_4\)&
\(\det M^R\)&\(\det M^L\)\\
\hline
\endhead
1 & \(1\) & \(1\) & \(1\) & \(1\) & \(1\) & \(1\) & \(1\) & \(P_1(y)\) & \(P_1(x)\) \\
2 & \(1\) & \(1\) & \(1\) & \(1\) & \(1\) & \(1\) & \(-1\) & \(P_3(y)\) & \(P_7(x)\) \\
3 & \(1\) & \(1\) & \(1\) & \(1\) & \(1\) & \(-1\) & \(1\) & \(P_3(y)\) & \(P_5(x)\) \\
4 & \(1\) & \(1\) & \(1\) & \(1\) & \(-1\) & \(1\) & \(1\) & \(P_7(y)\) & \(P_3(x)\) \\
5 & \(1\) & \(1\) & \(1\) & \(1\) & \(-1\) & \(-1\) & \(1\) & \(P_8(y)\) & \(P_4(x)\) \\
6 & \(1\) & \(1\) & \(1\) & \(-1\) & \(1\) & \(1\) & \(1\) & \(P_7(y)\) & \(P_5(x)\) \\
7 & \(1\) & \(1\) & \(1\) & \(-1\) & \(1\) & \(1\) & \(-1\) & \(P_8(y)\) & \(P_6(x)\) \\
8 & \(1\) & \(1\) & \(-1\) & \(1\) & \(1\) & \(1\) & \(1\) & \(P_5(y)\) & \(P_3(x)\) \\
9 & \(1\) & \(1\) & \(-1\) & \(1\) & \(1\) & \(1\) & \(-1\) & \(P_4(y)\) & \(P_8(x)\) \\
10 & \(1\) & \(1\) & \(-1\) & \(-1\) & \(1\) & \(1\) & \(1\) & \(P_6(y)\) & \(P_4(x)\) \\
11 & \(1\) & \(1\) & \(-1\) & \(-1\) & \(1\) & \(1\) & \(-1\) & \(P_2(y)\) & \(P_2(x)\) \\
12 & \(1\) & \(1\) & \(-1\) & \(-1\) & \(1\) & \(-1\) & \(-1\) & \(P_6(y)\) & \(P_8(x)\) \\
13 & \(1\) & \(1\) & \(-1\) & \(-1\) & \(-1\) & \(1\) & \(-1\) & \(P_4(y)\) & \(P_6(x)\) \\
14 & \(1\) & \(1\) & \(-1\) & \(-1\) & \(-1\) & \(-1\) & \(-1\) & \(P_5(y)\) & \(P_7(x)\) \\
15 & \(1\) & \(-1\) & \(1\) & \(1\) & \(1\) & \(-1\) & \(1\) & \(P_1(y)\) & \(P_4(x)\) \\
16 & \(1\) & \(-1\) & \(-1\) & \(1\) & \(1\) & \(1\) & \(1\) & \(P_4(y)\) & \(P_1(x)\) \\
17 & \(1\) & \(-1\) & \(-1\) & \(1\) & \(1\) & \(-1\) & \(1\) & \(P_5(y)\) & \(P_5(x)\) \\
18 & \(1\) & \(-1\) & \(-1\) & \(-1\) & \(1\) & \(1\) & \(1\) & \(P_2(y)\) & \(P_5(x)\) \\
19 & \(1\) & \(-1\) & \(-1\) & \(-1\) & \(-1\) & \(1\) & \(1\) & \(P_4(y)\) & \(P_4(x)\) \\
20 & \(1\) & \(-1\) & \(-1\) & \(-1\) & \(-1\) & \(1\) & \(-1\) & \(P_5(y)\) & \(P_2(x)\) \\
21 & \(-1\) & \(1\) & \(1\) & \(1\) & \(1\) & \(1\) & \(-1\) & \(P_8(y)\) & \(P_1(x)\) \\
22 & \(-1\) & \(1\) & \(1\) & \(1\) & \(-1\) & \(1\) & \(1\) & \(P_1(y)\) & \(P_8(x)\) \\
23 & \(-1\) & \(1\) & \(1\) & \(1\) & \(-1\) & \(1\) & \(-1\) & \(P_3(y)\) & \(P_3(x)\) \\
24 & \(-1\) & \(1\) & \(1\) & \(1\) & \(-1\) & \(-1\) & \(1\) & \(P_3(y)\) & \(P_2(x)\) \\
25 & \(-1\) & \(1\) & \(1\) & \(-1\) & \(-1\) & \(-1\) & \(1\) & \(P_8(y)\) & \(P_8(x)\) \\
26 & \(-1\) & \(1\) & \(-1\) & \(1\) & \(1\) & \(1\) & \(-1\) & \(P_2(y)\) & \(P_3(x)\) \\
27 & \(-1\) & \(-1\) & \(1\) & \(1\) & \(1\) & \(-1\) & \(1\) & \(P_7(y)\) & \(P_2(x)\) \\
28 & \(-1\) & \(-1\) & \(1\) & \(1\) & \(-1\) & \(-1\) & \(1\) & \(P_1(y)\) & \(P_6(x)\) \\
29 & \(-1\) & \(-1\) & \(1\) & \(-1\) & \(-1\) & \(-1\) & \(1\) & \(P_7(y)\) & \(P_7(x)\) \\
30 & \(-1\) & \(-1\) & \(-1\) & \(1\) & \(1\) & \(1\) & \(1\) & \(P_2(y)\) & \(P_7(x)\) \\
31 & \(-1\) & \(-1\) & \(-1\) & \(1\) & \(1\) & \(1\) & \(-1\) & \(P_6(y)\) & \(P_1(x)\) \\
32 & \(-1\) & \(-1\) & \(-1\) & \(1\) & \(1\) & \(-1\) & \(1\) & \(P_6(y)\) & \(P_6(x)\) \\
\hline
\end{longtable}
\normalsize
\setlength{\tabcolsep}{6pt}%
\renewcommand{\arraystretch}{1}%

Since each \(P_j\) is a permutation of the universal positive polynomial
\(P\), \cref{lem:P-positive} shows that both determinants are strictly positive
for every nonzero \(y\).  Hence every admissible row defines a real division
algebra.

\subsection*{The \(96\) excluded cases}

A sign vector \(\sigma\in\{\pm1\}^7\) is called \emph{excluded} if the
verification gives a nonzero vector
\[
  y(\sigma)\in K^8,
  \qquad
  K=\mathbb Q(\theta),\quad \theta^4=2,
\]
such that
\[
  \det M^R_\sigma(y(\sigma))=0.
\]
The following table lists all excluded sign vectors and their singularity
witnesses.  All omitted coordinates of \(y(\sigma)\) are zero.

\scriptsize
\setlength{\LTleft}{0pt}%
\setlength{\LTright}{0pt}%
\setlength{\tabcolsep}{3pt}%
\renewcommand{\arraystretch}{0.96}%
\begin{longtable}{@{}c|ccccccc|p{0.34\linewidth}@{}}
\hline
No.&\(\psi_2\)&\(\psi_4\)&\(\beta_1\)&\(\omega_1\)&\(\rho_2\)&\(\delta_1\)&\(\delta_4\)&
Nonzero coordinates of \(y\)\\
\hline
\endfirsthead
\hline
No.&\(\psi_2\)&\(\psi_4\)&\(\beta_1\)&\(\omega_1\)&\(\rho_2\)&\(\delta_1\)&\(\delta_4\)&
Nonzero coordinates of \(y\)\\
\hline
\endhead
1 & \(-1\) & \(-1\) & \(-1\) & \(-1\) & \(-1\) & \(-1\) & \(-1\) & \(y_0 = 1, y_1 = 2^{1/4}, y_4 = 1\) \\
2 & \(-1\) & \(-1\) & \(-1\) & \(-1\) & \(-1\) & \(-1\) & \(1\) & \(y_0 = 1, y_1 = 2^{1/4}, y_4 = 1\) \\
3 & \(-1\) & \(-1\) & \(-1\) & \(-1\) & \(-1\) & \(1\) & \(-1\) & \(y_0 = 1, y_1 = 2^{1/4}, y_4 = 1\) \\
4 & \(-1\) & \(-1\) & \(-1\) & \(-1\) & \(-1\) & \(1\) & \(1\) & \(y_0 = 1, y_1 = 2^{1/4}, y_4 = 1\) \\
5 & \(-1\) & \(-1\) & \(-1\) & \(-1\) & \(1\) & \(-1\) & \(-1\) & \(y_0 = 2^{1/4}, y_1 = 1, y_4 = 1\) \\
6 & \(-1\) & \(-1\) & \(-1\) & \(-1\) & \(1\) & \(-1\) & \(1\) & \(y_0 = 2^{1/4}, y_1 = 1, y_4 = 1\) \\
7 & \(-1\) & \(-1\) & \(-1\) & \(-1\) & \(1\) & \(1\) & \(-1\) & \(y_0 = 2^{1/4}, y_1 = 1, y_4 = 1\) \\
8 & \(-1\) & \(-1\) & \(-1\) & \(-1\) & \(1\) & \(1\) & \(1\) & \(y_0 = 2^{1/4}, y_1 = 1, y_4 = 1\) \\
9 & \(-1\) & \(-1\) & \(-1\) & \(1\) & \(-1\) & \(-1\) & \(-1\) & \(y_0 = 2^{1/4}, y_1 = 1, y_4 = 1\) \\
10 & \(-1\) & \(-1\) & \(-1\) & \(1\) & \(-1\) & \(-1\) & \(1\) & \(y_0 = 2^{1/4}, y_1 = 1, y_4 = 1\) \\
11 & \(-1\) & \(-1\) & \(-1\) & \(1\) & \(-1\) & \(1\) & \(-1\) & \(y_0 = 2^{1/4}, y_1 = 1, y_4 = 1\) \\
12 & \(-1\) & \(-1\) & \(-1\) & \(1\) & \(-1\) & \(1\) & \(1\) & \(y_0 = 2^{1/4}, y_1 = 1, y_4 = 1\) \\
13 & \(-1\) & \(-1\) & \(-1\) & \(1\) & \(1\) & \(-1\) & \(-1\) & \(y_0 = 1, y_1 = 1, y_5 = 2^{1/4}\) \\
14 & \(-1\) & \(-1\) & \(1\) & \(-1\) & \(-1\) & \(-1\) & \(-1\) & \(y_0 = 2^{1/4}, y_1 = 1, y_5 = 1\) \\
15 & \(-1\) & \(-1\) & \(1\) & \(-1\) & \(-1\) & \(1\) & \(-1\) & \(y_0 = 1, y_1 = 2^{1/4}, y_5 = 1\) \\
16 & \(-1\) & \(-1\) & \(1\) & \(-1\) & \(-1\) & \(1\) & \(1\) & \(y_0 = 2^{1/4}, y_1 = 1, y_5 = 1\) \\
17 & \(-1\) & \(-1\) & \(1\) & \(-1\) & \(1\) & \(-1\) & \(-1\) & \(y_0 = 1, y_1 = 1, y_4 = 2^{1/4}\) \\
18 & \(-1\) & \(-1\) & \(1\) & \(-1\) & \(1\) & \(-1\) & \(1\) & \(y_0 = 1, y_1 = 1, y_4 = 2^{1/4}\) \\
19 & \(-1\) & \(-1\) & \(1\) & \(-1\) & \(1\) & \(1\) & \(-1\) & \(y_0 = 1, y_1 = 1, y_4 = 2^{1/4}\) \\
20 & \(-1\) & \(-1\) & \(1\) & \(-1\) & \(1\) & \(1\) & \(1\) & \(y_0 = 1, y_1 = 1, y_4 = 2^{1/4}\) \\
21 & \(-1\) & \(-1\) & \(1\) & \(1\) & \(-1\) & \(-1\) & \(-1\) & \(y_0 = 2^{1/4}, y_1 = 1, y_5 = 1\) \\
22 & \(-1\) & \(-1\) & \(1\) & \(1\) & \(-1\) & \(1\) & \(-1\) & \(y_0 = 1, y_1 = 2^{1/4}, y_5 = 1\) \\
23 & \(-1\) & \(-1\) & \(1\) & \(1\) & \(-1\) & \(1\) & \(1\) & \(y_0 = 2^{1/4}, y_1 = 1, y_5 = 1\) \\
24 & \(-1\) & \(-1\) & \(1\) & \(1\) & \(1\) & \(-1\) & \(-1\) & \(y_0 = 2^{1/4}, y_1 = 1, y_5 = 1\) \\
25 & \(-1\) & \(-1\) & \(1\) & \(1\) & \(1\) & \(1\) & \(-1\) & \(y_0 = 1, y_1 = 2^{1/4}, y_5 = 1\) \\
26 & \(-1\) & \(-1\) & \(1\) & \(1\) & \(1\) & \(1\) & \(1\) & \(y_0 = 2^{1/4}, y_1 = 1, y_5 = 1\) \\
27 & \(-1\) & \(1\) & \(-1\) & \(-1\) & \(-1\) & \(-1\) & \(-1\) & \(y_0 = 1, y_1 = 2^{1/4}, y_4 = 1\) \\
28 & \(-1\) & \(1\) & \(-1\) & \(-1\) & \(-1\) & \(-1\) & \(1\) & \(y_0 = 1, y_1 = 2^{1/4}, y_4 = 1\) \\
29 & \(-1\) & \(1\) & \(-1\) & \(-1\) & \(-1\) & \(1\) & \(-1\) & \(y_0 = 1, y_1 = 2^{1/4}, y_4 = 1\) \\
30 & \(-1\) & \(1\) & \(-1\) & \(-1\) & \(-1\) & \(1\) & \(1\) & \(y_0 = 1, y_1 = 2^{1/4}, y_4 = 1\) \\
31 & \(-1\) & \(1\) & \(-1\) & \(-1\) & \(1\) & \(-1\) & \(-1\) & \(y_0 = 2^{1/4}, y_1 = 1, y_4 = 1\) \\
32 & \(-1\) & \(1\) & \(-1\) & \(-1\) & \(1\) & \(-1\) & \(1\) & \(y_0 = 2^{1/4}, y_1 = 1, y_4 = 1\) \\
33 & \(-1\) & \(1\) & \(-1\) & \(-1\) & \(1\) & \(1\) & \(-1\) & \(y_0 = 2^{1/4}, y_1 = 1, y_4 = 1\) \\
34 & \(-1\) & \(1\) & \(-1\) & \(-1\) & \(1\) & \(1\) & \(1\) & \(y_0 = 2^{1/4}, y_1 = 1, y_4 = 1\) \\
35 & \(-1\) & \(1\) & \(-1\) & \(1\) & \(-1\) & \(-1\) & \(-1\) & \(y_0 = 2^{1/4}, y_1 = 1, y_4 = 1\) \\
36 & \(-1\) & \(1\) & \(-1\) & \(1\) & \(-1\) & \(-1\) & \(1\) & \(y_0 = 2^{1/4}, y_1 = 1, y_4 = 1\) \\
37 & \(-1\) & \(1\) & \(-1\) & \(1\) & \(-1\) & \(1\) & \(-1\) & \(y_0 = 2^{1/4}, y_1 = 1, y_4 = 1\) \\
38 & \(-1\) & \(1\) & \(-1\) & \(1\) & \(-1\) & \(1\) & \(1\) & \(y_0 = 2^{1/4}, y_1 = 1, y_4 = 1\) \\
39 & \(-1\) & \(1\) & \(-1\) & \(1\) & \(1\) & \(-1\) & \(-1\) & \(y_0 = 2^{1/4}, y_4 = 1, y_5 = 1\) \\
40 & \(-1\) & \(1\) & \(-1\) & \(1\) & \(1\) & \(-1\) & \(1\) & \(y_0 = 1, y_1 = 1, y_5 = 2^{1/4}\) \\
41 & \(-1\) & \(1\) & \(-1\) & \(1\) & \(1\) & \(1\) & \(1\) & \(y_0 = 2^{1/4}, y_4 = 1, y_5 = 1\) \\
42 & \(-1\) & \(1\) & \(1\) & \(-1\) & \(-1\) & \(-1\) & \(-1\) & \(y_0 = 1, y_1 = 2^{1/4}, y_5 = 1\) \\
43 & \(-1\) & \(1\) & \(1\) & \(-1\) & \(-1\) & \(1\) & \(-1\) & \(y_0 = 1, y_4 = 2^{1/4}, y_5 = 1\) \\
44 & \(-1\) & \(1\) & \(1\) & \(-1\) & \(-1\) & \(1\) & \(1\) & \(y_0 = 2^{1/4}, y_4 = 1, y_5 = 1\) \\
45 & \(-1\) & \(1\) & \(1\) & \(-1\) & \(1\) & \(-1\) & \(-1\) & \(y_0 = 1, y_1 = 1, y_4 = 2^{1/4}\) \\
46 & \(-1\) & \(1\) & \(1\) & \(-1\) & \(1\) & \(-1\) & \(1\) & \(y_0 = 1, y_1 = 1, y_4 = 2^{1/4}\) \\
47 & \(-1\) & \(1\) & \(1\) & \(-1\) & \(1\) & \(1\) & \(-1\) & \(y_0 = 1, y_1 = 1, y_4 = 2^{1/4}\) \\
48 & \(-1\) & \(1\) & \(1\) & \(-1\) & \(1\) & \(1\) & \(1\) & \(y_0 = 1, y_1 = 1, y_4 = 2^{1/4}\) \\
49 & \(-1\) & \(1\) & \(1\) & \(1\) & \(-1\) & \(-1\) & \(-1\) & \(y_0 = 1, y_1 = 2^{1/4}, y_5 = 1\) \\
50 & \(-1\) & \(1\) & \(1\) & \(1\) & \(1\) & \(-1\) & \(-1\) & \(y_0 = 1, y_1 = 2^{1/4}, y_5 = 1\) \\
51 & \(-1\) & \(1\) & \(1\) & \(1\) & \(1\) & \(-1\) & \(1\) & \(y_0 = 1, y_4 = 2^{1/4}, y_5 = 1\) \\
52 & \(-1\) & \(1\) & \(1\) & \(1\) & \(1\) & \(1\) & \(1\) & \(y_0 = 2^{1/4}, y_4 = 1, y_5 = 1\) \\
53 & \(1\) & \(-1\) & \(-1\) & \(-1\) & \(-1\) & \(-1\) & \(-1\) & \(y_0 = 1, y_1 = 1, y_5 = 2^{1/4}\) \\
54 & \(1\) & \(-1\) & \(-1\) & \(-1\) & \(-1\) & \(-1\) & \(1\) & \(y_0 = 1, y_4 = 1, y_5 = 2^{1/4}\) \\
55 & \(1\) & \(-1\) & \(-1\) & \(-1\) & \(1\) & \(-1\) & \(-1\) & \(y_0 = 1, y_1 = 1, y_5 = 2^{1/4}\) \\
56 & \(1\) & \(-1\) & \(-1\) & \(-1\) & \(1\) & \(-1\) & \(1\) & \(y_0 = 2^{1/4}, y_4 = 1, y_5 = 1\) \\
57 & \(1\) & \(-1\) & \(-1\) & \(-1\) & \(1\) & \(1\) & \(-1\) & \(y_0 = 2^{1/4}, y_4 = 1, y_5 = 1\) \\
58 & \(1\) & \(-1\) & \(-1\) & \(1\) & \(-1\) & \(-1\) & \(-1\) & \(y_0 = 1, y_1 = 2^{1/4}, y_4 = 1\) \\
59 & \(1\) & \(-1\) & \(-1\) & \(1\) & \(-1\) & \(-1\) & \(1\) & \(y_0 = 1, y_1 = 2^{1/4}, y_4 = 1\) \\
60 & \(1\) & \(-1\) & \(-1\) & \(1\) & \(-1\) & \(1\) & \(-1\) & \(y_0 = 1, y_1 = 2^{1/4}, y_4 = 1\) \\
61 & \(1\) & \(-1\) & \(-1\) & \(1\) & \(-1\) & \(1\) & \(1\) & \(y_0 = 1, y_1 = 2^{1/4}, y_4 = 1\) \\
62 & \(1\) & \(-1\) & \(-1\) & \(1\) & \(1\) & \(-1\) & \(-1\) & \(y_0 = 1, y_1 = 1, y_5 = 2^{1/4}\) \\
63 & \(1\) & \(-1\) & \(-1\) & \(1\) & \(1\) & \(1\) & \(-1\) & \(y_0 = 1, y_4 = 1, y_5 = 2^{1/4}\) \\
64 & \(1\) & \(-1\) & \(1\) & \(-1\) & \(-1\) & \(-1\) & \(-1\) & \(y_0 = 1, y_1 = 1, y_4 = 2^{1/4}\) \\
65 & \(1\) & \(-1\) & \(1\) & \(-1\) & \(-1\) & \(-1\) & \(1\) & \(y_0 = 1, y_1 = 1, y_4 = 2^{1/4}\) \\
66 & \(1\) & \(-1\) & \(1\) & \(-1\) & \(-1\) & \(1\) & \(-1\) & \(y_0 = 1, y_1 = 1, y_4 = 2^{1/4}\) \\
67 & \(1\) & \(-1\) & \(1\) & \(-1\) & \(-1\) & \(1\) & \(1\) & \(y_0 = 1, y_1 = 1, y_4 = 2^{1/4}\) \\
68 & \(1\) & \(-1\) & \(1\) & \(-1\) & \(1\) & \(-1\) & \(-1\) & \(y_0 = 2^{1/4}, y_1 = 1, y_5 = 1\) \\
69 & \(1\) & \(-1\) & \(1\) & \(-1\) & \(1\) & \(-1\) & \(1\) & \(y_0 = 2^{1/4}, y_4 = 1, y_5 = 1\) \\
70 & \(1\) & \(-1\) & \(1\) & \(-1\) & \(1\) & \(1\) & \(-1\) & \(y_0 = 1, y_1 = 2^{1/4}, y_5 = 1\) \\
71 & \(1\) & \(-1\) & \(1\) & \(-1\) & \(1\) & \(1\) & \(1\) & \(y_0 = 2^{1/4}, y_1 = 1, y_5 = 1\) \\
72 & \(1\) & \(-1\) & \(1\) & \(1\) & \(-1\) & \(-1\) & \(-1\) & \(y_0 = 2^{1/4}, y_1 = 1, y_5 = 1\) \\
73 & \(1\) & \(-1\) & \(1\) & \(1\) & \(-1\) & \(-1\) & \(1\) & \(y_0 = 2^{1/4}, y_4 = 1, y_5 = 1\) \\
74 & \(1\) & \(-1\) & \(1\) & \(1\) & \(-1\) & \(1\) & \(-1\) & \(y_0 = 1, y_1 = 2^{1/4}, y_5 = 1\) \\
75 & \(1\) & \(-1\) & \(1\) & \(1\) & \(-1\) & \(1\) & \(1\) & \(y_0 = 2^{1/4}, y_1 = 1, y_5 = 1\) \\
76 & \(1\) & \(-1\) & \(1\) & \(1\) & \(1\) & \(-1\) & \(-1\) & \(y_0 = 2^{1/4}, y_1 = 1, y_5 = 1\) \\
77 & \(1\) & \(-1\) & \(1\) & \(1\) & \(1\) & \(1\) & \(-1\) & \(y_0 = 1, y_1 = 2^{1/4}, y_5 = 1\) \\
78 & \(1\) & \(-1\) & \(1\) & \(1\) & \(1\) & \(1\) & \(1\) & \(y_0 = 2^{1/4}, y_1 = 1, y_5 = 1\) \\
79 & \(1\) & \(1\) & \(-1\) & \(-1\) & \(-1\) & \(-1\) & \(1\) & \(y_0 = 1, y_1 = 1, y_5 = 2^{1/4}\) \\
80 & \(1\) & \(1\) & \(-1\) & \(-1\) & \(-1\) & \(1\) & \(1\) & \(y_0 = 1, y_4 = 1, y_5 = 2^{1/4}\) \\
81 & \(1\) & \(1\) & \(-1\) & \(-1\) & \(1\) & \(-1\) & \(1\) & \(y_0 = 1, y_1 = 1, y_5 = 2^{1/4}\) \\
82 & \(1\) & \(1\) & \(-1\) & \(1\) & \(-1\) & \(-1\) & \(-1\) & \(y_0 = 1, y_1 = 2^{1/4}, y_4 = 1\) \\
83 & \(1\) & \(1\) & \(-1\) & \(1\) & \(-1\) & \(-1\) & \(1\) & \(y_0 = 1, y_1 = 2^{1/4}, y_4 = 1\) \\
84 & \(1\) & \(1\) & \(-1\) & \(1\) & \(-1\) & \(1\) & \(-1\) & \(y_0 = 1, y_1 = 2^{1/4}, y_4 = 1\) \\
85 & \(1\) & \(1\) & \(-1\) & \(1\) & \(-1\) & \(1\) & \(1\) & \(y_0 = 1, y_1 = 2^{1/4}, y_4 = 1\) \\
86 & \(1\) & \(1\) & \(-1\) & \(1\) & \(1\) & \(-1\) & \(-1\) & \(y_0 = 1, y_4 = 1, y_5 = 2^{1/4}\) \\
87 & \(1\) & \(1\) & \(-1\) & \(1\) & \(1\) & \(-1\) & \(1\) & \(y_0 = 1, y_1 = 1, y_5 = 2^{1/4}\) \\
88 & \(1\) & \(1\) & \(1\) & \(-1\) & \(-1\) & \(-1\) & \(-1\) & \(y_0 = 1, y_1 = 1, y_4 = 2^{1/4}\) \\
89 & \(1\) & \(1\) & \(1\) & \(-1\) & \(-1\) & \(-1\) & \(1\) & \(y_0 = 1, y_1 = 1, y_4 = 2^{1/4}\) \\
90 & \(1\) & \(1\) & \(1\) & \(-1\) & \(-1\) & \(1\) & \(-1\) & \(y_0 = 1, y_1 = 1, y_4 = 2^{1/4}\) \\
91 & \(1\) & \(1\) & \(1\) & \(-1\) & \(-1\) & \(1\) & \(1\) & \(y_0 = 1, y_1 = 1, y_4 = 2^{1/4}\) \\
92 & \(1\) & \(1\) & \(1\) & \(-1\) & \(1\) & \(-1\) & \(-1\) & \(y_0 = 1, y_1 = 2^{1/4}, y_5 = 1\) \\
93 & \(1\) & \(1\) & \(1\) & \(-1\) & \(1\) & \(-1\) & \(1\) & \(y_0 = 1, y_4 = 2^{1/4}, y_5 = 1\) \\
94 & \(1\) & \(1\) & \(1\) & \(1\) & \(-1\) & \(-1\) & \(-1\) & \(y_0 = 1, y_1 = 2^{1/4}, y_5 = 1\) \\
95 & \(1\) & \(1\) & \(1\) & \(1\) & \(-1\) & \(1\) & \(-1\) & \(y_0 = 1, y_4 = 2^{1/4}, y_5 = 1\) \\
96 & \(1\) & \(1\) & \(1\) & \(1\) & \(1\) & \(-1\) & \(-1\) & \(y_0 = 1, y_1 = 2^{1/4}, y_5 = 1\) \\
\hline
\end{longtable}
\normalsize
\setlength{\tabcolsep}{6pt}%
\renewcommand{\arraystretch}{1}%

The Sage script verifies each identity
\[
  \det M^R_\sigma(y(\sigma))=0
\]
exactly in \(K\).  Thus right multiplication by \(y(\sigma)\) is singular, and
the corresponding algebra has a zero divisor.

\subsection*{Partition}

The two tables contain \(32\) admissible vectors and \(96\) excluded vectors.
They are disjoint, and
\[
  32+96=128=2^7.
\]
Therefore they partition the full seven-sign family.  Consequently precisely
\(32\) of the \(128\) seven-sign normal forms define real division algebras.

\section{SageMath verification script for the \texorpdfstring{\(Q_8\)}{Q8} verification}
\label{app:sage-Q8}

This appendix records the exact verification script for \ref{app:Q8}.  The
script performs the following tasks:
\begin{enumerate}[label=\textup{(\arabic*)}]
  \item constructs the multiplication table of \(Q_8\);
  \item constructs the normal-form table \(\widehat C_\sigma\);
  \item constructs the right and left multiplication matrices
  \(M^R_\sigma(y)\) and \(M^L_\sigma(y)\);
  \item verifies the determinant identities for the \(32\) admissible cases;
  \item verifies the singularity witnesses for the \(96\) excluded cases.
\end{enumerate}
The polynomial computations are performed over
\[
  \Z[y_0,\ldots,y_7],
\]
and the singularity witnesses are checked over the exact number field
\[
  K=\mathbb Q(\theta),
  \qquad
  \theta^4=2.
\]
The expected output is the partition
\[
  128=32+96,
\]
where the \(32\) admissible cases satisfy the printed pair-radial determinant
identities and the remaining \(96\) cases have the printed exact singularity
witnesses.

\begin{lstlisting}[language=Python]
# SageMath verification script for the Q8 verification.
# This script is exact. No floating-point arithmetic is used.

from itertools import product

#------------------------------------------------------------
# Polynomial ring and variables
#------------------------------------------------------------
R = PolynomialRing(ZZ, ['y0','y1','y2','y3','y4','y5','y6','y7'])
y = R.gens()

#------------------------------------------------------------
# Q8 group model
# Elements are indexed as:
# 0=1, 1=i, 2=-1, 3=-i, 4=k, 5=j, 6=-k, 7=-j.
# We represent an element as (sign, unit), where unit in {0,1,2,3}
# means 1,i,j,k, and sign in {1,-1}.
#------------------------------------------------------------
index_to_pair = {
    0:( 1,0), 1:( 1,1), 2:(-1,0), 3:(-1,1),
    4:( 1,3), 5:( 1,2), 6:(-1,3), 7:(-1,2),
}
pair_to_index = {v:k for k,v in index_to_pair.items()}

def unit_mul(u,v):
    if u == 0:
        return (1,v)
    if v == 0:
        return (1,u)
    if u == v:
        return (-1,0)
    if (u,v) == (1,2): return (1,3)   # i*j=k
    if (u,v) == (2,3): return (1,1)   # j*k=i
    if (u,v) == (3,1): return (1,2)   # k*i=j
    if (u,v) == (2,1): return (-1,3)  # j*i=-k
    if (u,v) == (3,2): return (-1,1)  # k*j=-i
    if (u,v) == (1,3): return (-1,2)  # i*k=-j
    raise ValueError("Invalid unit product")

def q8_mul(a,b):
    sa,ua = index_to_pair[a]
    sb,ub = index_to_pair[b]
    s,u = unit_mul(ua,ub)
    return pair_to_index[(sa*sb*s,u)]

def q8_inv(a):
    for b in range(8):
        if q8_mul(a,b) == 0 and q8_mul(b,a) == 0:
            return b
    raise ValueError("No inverse found")

for a in range(8):
    assert q8_mul(0,a) == a
    assert q8_mul(a,0) == a
    assert q8_mul(a,q8_inv(a)) == 0
    assert q8_mul(q8_inv(a),a) == 0

#------------------------------------------------------------
# Normal-form sign table C_sigma.
# sigma=(psi2,psi4,beta1,omega1,rho2,delta1,delta4)
#------------------------------------------------------------
def C_table(sigma):
    psi2, psi4, beta1, omega1, rho2, delta1, delta4 = sigma
    C = matrix(ZZ, 8, 8, 1)
    C[0,:] = vector(ZZ, [1,1,1,1,1,1,1,1])
    C[1,:] = vector(ZZ, [1,1,1,-1,-omega1,delta1,omega1,delta1])
    C[2,:] = vector(ZZ, [1,-1,-1,1,-1,1,1,-1])
    C[3,:] = vector(ZZ, [1,1,-1,1,omega1,-delta1,omega1,delta1])
    C[4,:] = vector(ZZ, [1,1,1,1,psi2,delta4,-psi2,-delta4])
    C[5,:] = vector(ZZ, [1,beta1,-1,beta1,rho2,psi4,-rho2,psi4])
    C[6,:] = vector(ZZ, [1,1,-1,-1,psi2,delta4,psi2,delta4])
    C[7,:] = vector(ZZ, [1,-beta1,1,beta1,rho2,-psi4,rho2,psi4])
    return C

#------------------------------------------------------------
# Multiplication matrices
#------------------------------------------------------------
def MR(sigma):
    C = C_table(sigma)
    M = matrix(R, 8, 8, 0)
    for a in range(8):
        for b in range(8):
            c = q8_mul(a,b)
            M[c,a] += C[a,b]*y[b]
    return M

def ML(sigma):
    C = C_table(sigma)
    M = matrix(R, 8, 8, 0)
    for b in range(8):
        for a in range(8):
            c = q8_mul(a,b)
            M[c,b] += C[a,b]*y[a]
    return M

#------------------------------------------------------------
# Pair-radial polynomials
#------------------------------------------------------------
A0 = y[0]^2 + y[2]^2
A1 = y[1]^2 + y[3]^2
A2 = y[4]^2 + y[6]^2
A3 = y[5]^2 + y[7]^2

def P(X0,X1,X2,X3):
    return (X0^2 + X1^2 + X2^2 + X3^2)^2 + \
           8*X0*(X1*X2^2 + X2*X3^2 + X3*X1^2 - X1*X2*X3)

P_list = [
    P(A0,A1,A2,A3), P(A0,A1,A3,A2),
    P(A1,A0,A2,A3), P(A1,A0,A3,A2),
    P(A2,A1,A0,A3), P(A2,A1,A3,A0),
    P(A3,A1,A2,A0), P(A3,A1,A0,A2),
]

#------------------------------------------------------------
# The 32 admissible rows.
# Format: (sigma, right_P_index, left_P_index).
#------------------------------------------------------------
admissible = [
    ((1,1,1,1,1,1,1), 1, 1),
    ((1,1,1,1,1,1,-1), 3, 7),
    ((1,1,1,1,1,-1,1), 3, 5),
    ((1,1,1,1,-1,1,1), 7, 3),
    ((1,1,1,1,-1,-1,1), 8, 4),
    ((1,1,1,-1,1,1,1), 7, 5),
    ((1,1,1,-1,1,1,-1), 8, 6),
    ((1,1,-1,1,1,1,1), 5, 3),
    ((1,1,-1,1,1,1,-1), 4, 8),
    ((1,1,-1,-1,1,1,1), 6, 4),
    ((1,1,-1,-1,1,1,-1), 2, 2),
    ((1,1,-1,-1,1,-1,-1), 6, 8),
    ((1,1,-1,-1,-1,1,-1), 4, 6),
    ((1,1,-1,-1,-1,-1,-1), 5, 7),
    ((1,-1,1,1,1,-1,1), 1, 4),
    ((1,-1,-1,1,1,1,1), 4, 1),
    ((1,-1,-1,1,1,-1,1), 5, 5),
    ((1,-1,-1,-1,1,1,1), 2, 5),
    ((1,-1,-1,-1,-1,1,1), 4, 4),
    ((1,-1,-1,-1,-1,1,-1), 5, 2),
    ((-1,1,1,1,1,1,-1), 8, 1),
    ((-1,1,1,1,-1,1,1), 1, 8),
    ((-1,1,1,1,-1,1,-1), 3, 3),
    ((-1,1,1,1,-1,-1,1), 3, 2),
    ((-1,1,1,-1,-1,-1,1), 8, 8),
    ((-1,1,-1,1,1,1,-1), 2, 3),
    ((-1,-1,1,1,1,-1,1), 7, 2),
    ((-1,-1,1,1,-1,-1,1), 1, 6),
    ((-1,-1,1,-1,-1,-1,1), 7, 7),
    ((-1,-1,-1,1,1,1,1), 2, 7),
    ((-1,-1,-1,1,1,1,-1), 6, 1),
    ((-1,-1,-1,1,1,-1,1), 6, 6)
]

#------------------------------------------------------------
# The 96 excluded rows.
# Format: (sigma, {coordinate_index: value}).
#------------------------------------------------------------
P0.<x> = PolynomialRing(QQ)
K.<theta> = NumberField(x^4 - 2)

excluded = [
    ((-1,-1,-1,-1,-1,-1,-1), {0:K(1), 1:theta, 4:K(1)}),
    ((-1,-1,-1,-1,-1,-1,1), {0:K(1), 1:theta, 4:K(1)}),
    ((-1,-1,-1,-1,-1,1,-1), {0:K(1), 1:theta, 4:K(1)}),
    ((-1,-1,-1,-1,-1,1,1), {0:K(1), 1:theta, 4:K(1)}),
    ((-1,-1,-1,-1,1,-1,-1), {0:theta, 1:K(1), 4:K(1)}),
    ((-1,-1,-1,-1,1,-1,1), {0:theta, 1:K(1), 4:K(1)}),
    ((-1,-1,-1,-1,1,1,-1), {0:theta, 1:K(1), 4:K(1)}),
    ((-1,-1,-1,-1,1,1,1), {0:theta, 1:K(1), 4:K(1)}),
    ((-1,-1,-1,1,-1,-1,-1), {0:theta, 1:K(1), 4:K(1)}),
    ((-1,-1,-1,1,-1,-1,1), {0:theta, 1:K(1), 4:K(1)}),
    ((-1,-1,-1,1,-1,1,-1), {0:theta, 1:K(1), 4:K(1)}),
    ((-1,-1,-1,1,-1,1,1), {0:theta, 1:K(1), 4:K(1)}),
    ((-1,-1,-1,1,1,-1,-1), {0:K(1), 1:K(1), 5:theta}),
    ((-1,-1,1,-1,-1,-1,-1), {0:theta, 1:K(1), 5:K(1)}),
    ((-1,-1,1,-1,-1,1,-1), {0:K(1), 1:theta, 5:K(1)}),
    ((-1,-1,1,-1,-1,1,1), {0:theta, 1:K(1), 5:K(1)}),
    ((-1,-1,1,-1,1,-1,-1), {0:K(1), 1:K(1), 4:theta}),
    ((-1,-1,1,-1,1,-1,1), {0:K(1), 1:K(1), 4:theta}),
    ((-1,-1,1,-1,1,1,-1), {0:K(1), 1:K(1), 4:theta}),
    ((-1,-1,1,-1,1,1,1), {0:K(1), 1:K(1), 4:theta}),
    ((-1,-1,1,1,-1,-1,-1), {0:theta, 1:K(1), 5:K(1)}),
    ((-1,-1,1,1,-1,1,-1), {0:K(1), 1:theta, 5:K(1)}),
    ((-1,-1,1,1,-1,1,1), {0:theta, 1:K(1), 5:K(1)}),
    ((-1,-1,1,1,1,-1,-1), {0:theta, 1:K(1), 5:K(1)}),
    ((-1,-1,1,1,1,1,-1), {0:K(1), 1:theta, 5:K(1)}),
    ((-1,-1,1,1,1,1,1), {0:theta, 1:K(1), 5:K(1)}),
    ((-1,1,-1,-1,-1,-1,-1), {0:K(1), 1:theta, 4:K(1)}),
    ((-1,1,-1,-1,-1,-1,1), {0:K(1), 1:theta, 4:K(1)}),
    ((-1,1,-1,-1,-1,1,-1), {0:K(1), 1:theta, 4:K(1)}),
    ((-1,1,-1,-1,-1,1,1), {0:K(1), 1:theta, 4:K(1)}),
    ((-1,1,-1,-1,1,-1,-1), {0:theta, 1:K(1), 4:K(1)}),
    ((-1,1,-1,-1,1,-1,1), {0:theta, 1:K(1), 4:K(1)}),
    ((-1,1,-1,-1,1,1,-1), {0:theta, 1:K(1), 4:K(1)}),
    ((-1,1,-1,-1,1,1,1), {0:theta, 1:K(1), 4:K(1)}),
    ((-1,1,-1,1,-1,-1,-1), {0:theta, 1:K(1), 4:K(1)}),
    ((-1,1,-1,1,-1,-1,1), {0:theta, 1:K(1), 4:K(1)}),
    ((-1,1,-1,1,-1,1,-1), {0:theta, 1:K(1), 4:K(1)}),
    ((-1,1,-1,1,-1,1,1), {0:theta, 1:K(1), 4:K(1)}),
    ((-1,1,-1,1,1,-1,-1), {0:theta, 4:K(1), 5:K(1)}),
    ((-1,1,-1,1,1,-1,1), {0:K(1), 1:K(1), 5:theta}),
    ((-1,1,-1,1,1,1,1), {0:theta, 4:K(1), 5:K(1)}),
    ((-1,1,1,-1,-1,-1,-1), {0:K(1), 1:theta, 5:K(1)}),
    ((-1,1,1,-1,-1,1,-1), {0:K(1), 4:theta, 5:K(1)}),
    ((-1,1,1,-1,-1,1,1), {0:theta, 4:K(1), 5:K(1)}),
    ((-1,1,1,-1,1,-1,-1), {0:K(1), 1:K(1), 4:theta}),
    ((-1,1,1,-1,1,-1,1), {0:K(1), 1:K(1), 4:theta}),
    ((-1,1,1,-1,1,1,-1), {0:K(1), 1:K(1), 4:theta}),
    ((-1,1,1,-1,1,1,1), {0:K(1), 1:K(1), 4:theta}),
    ((-1,1,1,1,-1,-1,-1), {0:K(1), 1:theta, 5:K(1)}),
    ((-1,1,1,1,1,-1,-1), {0:K(1), 1:theta, 5:K(1)}),
    ((-1,1,1,1,1,-1,1), {0:K(1), 4:theta, 5:K(1)}),
    ((-1,1,1,1,1,1,1), {0:theta, 4:K(1), 5:K(1)}),
    ((1,-1,-1,-1,-1,-1,-1), {0:K(1), 1:K(1), 5:theta}),
    ((1,-1,-1,-1,-1,-1,1), {0:K(1), 4:K(1), 5:theta}),
    ((1,-1,-1,-1,1,-1,-1), {0:K(1), 1:K(1), 5:theta}),
    ((1,-1,-1,-1,1,-1,1), {0:theta, 4:K(1), 5:K(1)}),
    ((1,-1,-1,-1,1,1,-1), {0:theta, 4:K(1), 5:K(1)}),
    ((1,-1,-1,1,-1,-1,-1), {0:K(1), 1:theta, 4:K(1)}),
    ((1,-1,-1,1,-1,-1,1), {0:K(1), 1:theta, 4:K(1)}),
    ((1,-1,-1,1,-1,1,-1), {0:K(1), 1:theta, 4:K(1)}),
    ((1,-1,-1,1,-1,1,1), {0:K(1), 1:theta, 4:K(1)}),
    ((1,-1,-1,1,1,-1,-1), {0:K(1), 1:K(1), 5:theta}),
    ((1,-1,-1,1,1,1,-1), {0:K(1), 4:K(1), 5:theta}),
    ((1,-1,1,-1,-1,-1,-1), {0:K(1), 1:K(1), 4:theta}),
    ((1,-1,1,-1,-1,-1,1), {0:K(1), 1:K(1), 4:theta}),
    ((1,-1,1,-1,-1,1,-1), {0:K(1), 1:K(1), 4:theta}),
    ((1,-1,1,-1,-1,1,1), {0:K(1), 1:K(1), 4:theta}),
    ((1,-1,1,-1,1,-1,-1), {0:theta, 1:K(1), 5:K(1)}),
    ((1,-1,1,-1,1,-1,1), {0:theta, 4:K(1), 5:K(1)}),
    ((1,-1,1,-1,1,1,-1), {0:K(1), 1:theta, 5:K(1)}),
    ((1,-1,1,-1,1,1,1), {0:theta, 1:K(1), 5:K(1)}),
    ((1,-1,1,1,-1,-1,-1), {0:theta, 1:K(1), 5:K(1)}),
    ((1,-1,1,1,-1,-1,1), {0:theta, 4:K(1), 5:K(1)}),
    ((1,-1,1,1,-1,1,-1), {0:K(1), 1:theta, 5:K(1)}),
    ((1,-1,1,1,-1,1,1), {0:theta, 1:K(1), 5:K(1)}),
    ((1,-1,1,1,1,-1,-1), {0:theta, 1:K(1), 5:K(1)}),
    ((1,-1,1,1,1,1,-1), {0:K(1), 1:theta, 5:K(1)}),
    ((1,-1,1,1,1,1,1), {0:theta, 1:K(1), 5:K(1)}),
    ((1,1,-1,-1,-1,-1,1), {0:K(1), 1:K(1), 5:theta}),
    ((1,1,-1,-1,-1,1,1), {0:K(1), 4:K(1), 5:theta}),
    ((1,1,-1,-1,1,-1,1), {0:K(1), 1:K(1), 5:theta}),
    ((1,1,-1,1,-1,-1,-1), {0:K(1), 1:theta, 4:K(1)}),
    ((1,1,-1,1,-1,-1,1), {0:K(1), 1:theta, 4:K(1)}),
    ((1,1,-1,1,-1,1,-1), {0:K(1), 1:theta, 4:K(1)}),
    ((1,1,-1,1,-1,1,1), {0:K(1), 1:theta, 4:K(1)}),
    ((1,1,-1,1,1,-1,-1), {0:K(1), 4:K(1), 5:theta}),
    ((1,1,-1,1,1,-1,1), {0:K(1), 1:K(1), 5:theta}),
    ((1,1,1,-1,-1,-1,-1), {0:K(1), 1:K(1), 4:theta}),
    ((1,1,1,-1,-1,-1,1), {0:K(1), 1:K(1), 4:theta}),
    ((1,1,1,-1,-1,1,-1), {0:K(1), 1:K(1), 4:theta}),
    ((1,1,1,-1,-1,1,1), {0:K(1), 1:K(1), 4:theta}),
    ((1,1,1,-1,1,-1,-1), {0:K(1), 1:theta, 5:K(1)}),
    ((1,1,1,-1,1,-1,1), {0:K(1), 4:theta, 5:K(1)}),
    ((1,1,1,1,-1,-1,-1), {0:K(1), 1:theta, 5:K(1)}),
    ((1,1,1,1,-1,1,-1), {0:K(1), 4:theta, 5:K(1)}),
    ((1,1,1,1,1,-1,-1), {0:K(1), 1:theta, 5:K(1)})
]

#------------------------------------------------------------
# Verify admissible determinant identities over ZZ[y0,...,y7].
#------------------------------------------------------------
for sigma, r_idx, l_idx in admissible:
    detR = MR(sigma).det()
    detL = ML(sigma).det()
    assert detR == P_list[r_idx-1]
    assert detL == P_list[l_idx-1]

#------------------------------------------------------------
# Verify excluded singularity witnesses over K.
#------------------------------------------------------------
def eval_poly_at_K(poly, coords):
    vals = [K(0)]*8
    for idx,val in coords.items():
        vals[idx] = K(val)
    return K(poly(*vals))

for sigma, coords in excluded:
    detR = MR(sigma).det()
    assert eval_poly_at_K(detR, coords) == 0

#------------------------------------------------------------
# Verify partition of the seven-sign family.
#------------------------------------------------------------
all_sigmas = set(product([1,-1], repeat=7))
adm_sigmas = set([tuple(sigma) for sigma,_,_ in admissible])
exc_sigmas = set([tuple(sigma) for sigma,_ in excluded])

assert len(adm_sigmas) == 32
assert len(exc_sigmas) == 96
assert adm_sigmas.isdisjoint(exc_sigmas)
assert adm_sigmas.union(exc_sigmas) == all_sigmas

print("Q8 verification verified exactly.")
\end{lstlisting}

\section{Orbit verification for the \texorpdfstring{\(Q_8\)}{Q8} classification}
\label{app:Q8-orbits}

This appendix computes the quotient of the \(32\) admissible \(Q_8\)-normal
forms by the full graded-isomorphism relation.

The equivalence relation is generated by
\[
  C\longmapsto C^\alpha d\chi,
\]
where
\[
  \alpha\in\Aut(Q_8),
  \qquad
  \chi:Q_8\to\{\pm1\},
  \qquad
  \chi(1)=1,
\]
and
\[
  (d\chi)(a,b)=\chi(a)\chi(b)\chi(ab).
\]
Since \(\chi\) is sign-valued, this agrees with
\[
  (d\chi)(a,b)=\frac{\chi(a)\chi(b)}{\chi(ab)}.
\]

We use the same ordering as in \ref{app:Q8}:
\[
  1,\quad i,\quad -1,\quad -i,\quad k,\quad j,\quad -k,\quad -j.
\]
The automorphism group of \(Q_8\) has order \(24\), and the group of normalized
sign cochains has order \(2^7=128\).  Thus the finite search involves
\[
  24\cdot128=3072
\]
transformations.

Using the numbering of the admissible rows in \ref{app:Q8}, the orbit
decomposition is the following finite certificate for the quotient.  The six
sets are pairwise disjoint, their union is \(\{1,\ldots,32\}\), and the script
checks that two admissible rows lie in the same set if and only if they are
related by a transformation \(C\mapsto C^\alpha d\chi\).
\[
\mathbf{x}=\{1,11\},
\]
\[
\mathbf{b}=\{2,5,6,8,12,13\},
\]
\[
\mathbf{d}=\{3,4,7,9,10,14\},
\]
\[
\mathbf{p}=\{15,18,22,26,28,30\},
\]
\[
\mathbf{q}=\{16,20,21,24,27,31\},
\]
and
\[
\mathbf{w}=\{17,19,23,25,29,32\}.
\]
Therefore the \(32\) admissible normal forms represent exactly six graded
isomorphism classes.

\begin{lstlisting}[language=Python]
# SageMath/Python verification for the Q8 orbit quotient.
# Exact sign arithmetic only. No floating-point computation is used.

from itertools import product

#------------------------------------------------------------
# Q8 group model.
# Ordering:
# 0=1, 1=i, 2=-1, 3=-i, 4=k, 5=j, 6=-k, 7=-j.
# Elements are represented as (sign, unit), where
# unit=0,1,2,3 means 1,i,j,k.
#------------------------------------------------------------
index_to_pair = {
    0:( 1,0), 1:( 1,1), 2:(-1,0), 3:(-1,1),
    4:( 1,3), 5:( 1,2), 6:(-1,3), 7:(-1,2)
}
pair_to_index = {v:k for k,v in index_to_pair.items()}

def unit_mul(u,v):
    if u == 0:
        return (1,v)
    if v == 0:
        return (1,u)
    if u == v:
        return (-1,0)
    D = {
        (1,2):(1,3),   # i*j=k
        (2,3):(1,1),   # j*k=i
        (3,1):(1,2),   # k*i=j
        (2,1):(-1,3),  # j*i=-k
        (3,2):(-1,1),  # k*j=-i
        (1,3):(-1,2)   # i*k=-j
    }
    return D[(u,v)]

def q8_mul(a,b):
    sa,ua = index_to_pair[a]
    sb,ub = index_to_pair[b]
    s,u = unit_mul(ua,ub)
    return pair_to_index[(sa*sb*s,u)]

mul = [[q8_mul(a,b) for b in range(8)] for a in range(8)]

def q8_inv(a):
    for b in range(8):
        if mul[a][b] == 0 and mul[b][a] == 0:
            return b
    raise ValueError("No inverse found")

#------------------------------------------------------------
# Generate all automorphisms of Q8.
# An automorphism is determined by the images of i and j.
# The images must be order-four elements from distinct cyclic subgroups.
#------------------------------------------------------------
order_four = [1,3,4,6,5,7]  # +/-i, +/-k, +/-j

autos = []
for im_i in order_four:
    for im_j in order_four:
        if im_j in (im_i, q8_inv(im_i)):
            continue

        im_k = mul[im_i][im_j]

        phi = [None]*8
        phi[0] = 0
        phi[2] = 2
        phi[1] = im_i
        phi[3] = q8_inv(im_i)
        phi[5] = im_j
        phi[7] = q8_inv(im_j)
        phi[4] = im_k
        phi[6] = q8_inv(im_k)

        if len(set(phi)) < 8:
            continue

        ok = True
        for a in range(8):
            for b in range(8):
                if phi[mul[a][b]] != mul[phi[a]][phi[b]]:
                    ok = False

        if ok and phi not in autos:
            autos.append(phi)

assert len(autos) == 24


def invert_perm(phi):
    inv = [0]*len(phi)
    for i,j in enumerate(phi):
        inv[j] = i
    return inv

#------------------------------------------------------------
# The seven-sign normal-form table.
# sigma=(psi2,psi4,beta1,omega1,rho2,delta1,delta4).
#------------------------------------------------------------
def C_table(sigma):
    psi2, psi4, beta1, omega1, rho2, delta1, delta4 = sigma

    rows = [
        [1,1,1,1,1,1,1,1],
        [1,1,1,-1,-omega1,delta1,omega1,delta1],
        [1,-1,-1,1,-1,1,1,-1],
        [1,1,-1,1,omega1,-delta1,omega1,delta1],
        [1,1,1,1,psi2,delta4,-psi2,-delta4],
        [1,beta1,-1,beta1,rho2,psi4,-rho2,psi4],
        [1,1,-1,-1,psi2,delta4,psi2,delta4],
        [1,-beta1,1,beta1,rho2,-psi4,rho2,psi4]
    ]

    return tuple(tuple(r) for r in rows)

#------------------------------------------------------------
# The 32 admissible sign vectors, in the numbering of Appendix Q8.
#------------------------------------------------------------
admissible = [
    (1,1,1,1,1,1,1),
    (1,1,1,1,1,1,-1),
    (1,1,1,1,1,-1,1),
    (1,1,1,1,-1,1,1),
    (1,1,1,1,-1,-1,1),
    (1,1,1,-1,1,1,1),
    (1,1,1,-1,1,1,-1),
    (1,1,-1,1,1,1,1),
    (1,1,-1,1,1,1,-1),
    (1,1,-1,-1,1,1,1),
    (1,1,-1,-1,1,1,-1),
    (1,1,-1,-1,1,-1,-1),
    (1,1,-1,-1,-1,1,-1),
    (1,1,-1,-1,-1,-1,-1),
    (1,-1,1,1,1,-1,1),
    (1,-1,-1,1,1,1,1),
    (1,-1,-1,1,1,-1,1),
    (1,-1,-1,-1,1,1,1),
    (1,-1,-1,-1,-1,1,1),
    (1,-1,-1,-1,-1,1,-1),
    (-1,1,1,1,1,1,-1),
    (-1,1,1,1,-1,1,1),
    (-1,1,1,1,-1,1,-1),
    (-1,1,1,1,-1,-1,1),
    (-1,1,1,-1,-1,-1,1),
    (-1,1,-1,1,1,1,-1),
    (-1,-1,1,1,1,-1,1),
    (-1,-1,1,1,-1,-1,1),
    (-1,-1,1,-1,-1,-1,1),
    (-1,-1,-1,1,1,1,1),
    (-1,-1,-1,1,1,1,-1),
    (-1,-1,-1,1,1,-1,1)
]

admissible_tables = {
    C_table(sigma): n+1 for n, sigma in enumerate(admissible)
}

#------------------------------------------------------------
# Normalized sign cochains chi: Q8 -> {+/-1}, chi(1)=1.
#------------------------------------------------------------
cochains = []
for values in product([1,-1], repeat=7):
    cochains.append((1,) + values)

assert len(cochains) == 128

#------------------------------------------------------------
# Transform C by C -> C^alpha d chi.
# Here C^alpha(a,b)=C(alpha^{-1}a, alpha^{-1}b).
# Since chi is sign-valued, chi(ab)^{-1}=chi(ab).
#------------------------------------------------------------
def transform(C, alpha, chi):
    alpha_inv = invert_perm(alpha)

    T = [[0]*8 for _ in range(8)]
    for a in range(8):
        for b in range(8):
            T[a][b] = (
                C[alpha_inv[a]][alpha_inv[b]]
                * chi[a] * chi[b] * chi[mul[a][b]]
            )

    return tuple(tuple(r) for r in T)

#------------------------------------------------------------
# Union-find for orbit computation.
#------------------------------------------------------------
parent = list(range(33))

def find(x):
    while parent[x] != x:
        parent[x] = parent[parent[x]]
        x = parent[x]
    return x

def union(a,b):
    ra, rb = find(a), find(b)
    if ra != rb:
        parent[rb] = ra

#------------------------------------------------------------
# Compute the equivalence relation induced on the 32 admissible tables.
#------------------------------------------------------------
for n, sigma in enumerate(admissible, start=1):
    C = C_table(sigma)

    for alpha in autos:
        for chi in cochains:
            T = transform(C, alpha, chi)

            if T in admissible_tables:
                m = admissible_tables[T]
                union(n,m)

#------------------------------------------------------------
# Extract orbits.
#------------------------------------------------------------
orbits = {}
for n in range(1,33):
    orbits.setdefault(find(n), []).append(n)

orbit_list = sorted(orbits.values(), key=lambda O: O[0])

expected = [
    [1,11],
    [2,5,6,8,12,13],
    [3,4,7,9,10,14],
    [15,18,22,26,28,30],
    [16,20,21,24,27,31],
    [17,19,23,25,29,32]
]

assert orbit_list == expected

print("Q8 orbit verification verified.")
print(orbit_list)
\end{lstlisting}

\section{The symbolic reduction for the cyclic obstruction}
\label{app:Z8}

This appendix records the linear relations, the six binary patterns, and
the isotopy actions used in \cref{prop:Z8-two-forms}.  It uses the
seventeen free coordinates \(u_1,\ldots,u_{17}\) in the order
\eqref{eq:Z8-free}.  All arithmetic in this part is over \(\F_2\).

\subsection*{From semilinear balance to six linear equations}

For left multiplication put \(F(p,j)=f(p,j)\); for right multiplication
put \(F(p,j)=f(j,p)\).  Fix \(p\) and \(q=p+d\), where
\(d\in\{1,2,3,5,6,7\}\), and write
\begin{align*}
 j_p(t)&=F(p+4,t)+F(p,t+4),\\
 s_{p,q}(t)&=F(q,t)+F(p,t+d),\\
 e_{p,q}(t)&=s_{p,q}(t)+j_p(t+d)+j_p(t)+s_{p,q}(t+4).
\end{align*}
All group indices are modulo eight.  These are the exponents of the
signed coefficients of \(J\), of \(S\), and of their commutation ratio:
\[
 JSv_t=(-1)^{e_{p,q}(t)}SJv_t.
\]
The balanced-cycle criterion therefore gives
\[
\begin{array}{ll}
 e_{p,q}(t)=1\quad\text{for all }t,
    &d=2,6,\\[2pt]
 e_{p,q}(t)=e_{p,q}(t+2d)\quad\text{for all }t,
    &d\text{ odd},\\[2pt]
 (e_{p,q}(0),e_{p,q}(d))\neq(0,0),
    &d\text{ odd}.
\end{array}
\]
Substitution into the affine family of \cref{lem:Z8-affine}, for both
choices of \(F\), reduces all the linear equalities to
\begin{equation}
\begin{aligned}
 u_1+u_5+u_{12}+u_{14}&=0,\\
 u_2+u_3+u_{14}+u_{15}+u_{17}&=0,\\
 u_4+u_5&=1,\\
 u_6+u_9+u_{13}+u_{14}+u_{17}&=1,\\
 u_8+u_{14}&=1,\\
 u_{10}+u_{12}&=0.
\end{aligned}
\label{eq:Z8-six-linear}
\end{equation}
The leading variables \(u_1,u_2,u_4,u_6,u_8,u_{10}\) are distinct, so
these six equations are independent and leave eleven free coordinates.
This reduction is an identity between linear systems, not a test of their
individual solutions.

\subsection*{The six patterns}

Define
\[
 x_1=u_5,\qquad x_2=u_3+u_{13},\qquad
 x_3=u_5+u_{14},\qquad x_4=u_3+u_{17}.
\]
Modulo \eqref{eq:Z8-six-linear}, all the conditions
\((e_{p,q}(0),e_{p,q}(d))\neq(0,0)\) reduce to requiring that each of
the following eight pairs be different from \((0,0)\):
\begin{equation}
\begin{array}{ll}
 (x_1,x_2+x_3+x_4), &(x_1,1+x_4),\\
 (x_2,x_2+x_3+x_4), &(x_2,1+x_4),\\
 (x_3,x_1+x_2+x_4), &(x_3,1+x_1+x_3+x_4),\\
 (x_1+x_2+x_3,x_1+x_2+x_4),
 &(x_1+x_2+x_3,1+x_1+x_3+x_4).
\end{array}
\label{eq:Z8-eight-pairs}
\end{equation}
These conditions can be solved directly.  If \(x_4=1\), the second and
fourth pairs force \(x_1=x_2=1\), and either value of \(x_3\) works.
If \(x_4=0\) and \(x_2=0\), the third pair forces \(x_3=1\), and
either value of \(x_1\) works.  If \(x_4=0\) and \(x_2=1\), the
first and last two rows leave exactly
\((x_1,x_3)=(0,0)\) or \((1,1)\).  Hence the complete list is
\begin{equation}
 (0,1,0,0),\ (0,0,1,0),\ (1,0,1,0),\
 (1,1,1,0),\ (1,1,0,1),\ (1,1,1,1).
 \label{eq:Z8-six-patterns}
\end{equation}
Each pattern fixes four independent linear forms in the eleven free
coordinates, leaving seven sign parameters.

\subsection*{Normalizing the homogeneous isotopes}

Let \(B\) be a normalized table obtained from a hypothetical division
algebra by \eqref{eq:Z8-isotope} or by automorphic relabelling.
Its even restriction has tesseranion type.  The inversion automorphism
of \(\Z_4\) sends \(C_{\T}\) to a sign coboundary of \(C_{\T}\),
with cochain \((1,1,1,-1)\) in the ordering \(0,1,2,3\).
Thus a sign change alone can normalize the even restriction to \(C_{\T}\).
One can choose its cochain to have \(\chi(2)=1\): the two choices differ
by the nontrivial sign character of the even subgroup.

With \(\chi(0)=\chi(1)=\chi(2)=1\), this normalization is given explicitly by
\begin{align*}
 \chi(4)&=B(2,2),&
 \chi(6)&=B(2,4)B(2,2),\\
 \chi(3)&=B(1,2),&
 \chi(5)&=B(1,4)\chi(4),&
 \chi(7)&=B(1,6)\chi(6).
\end{align*}
Write \(N(B)=B\,d\chi\).  Its even block is \(C_{\T}\), and its entries
\((1,2),(1,4),(1,6)\) are all \(+1\).

Let \(\mathcal L\) denote \(C\mapsto N(B_{1,0})\), let
\(\mathcal R\) denote \(C\mapsto N(B_{0,1})\), and let
\(\mathcal A\) denote the automorphic relabelling
\(C(i,j)\mapsto C(3i,3j)\), followed by \(N\).
Substitution in the four binary invariants gives the affine actions
\begin{align}
 \mathcal L(x)&=(1+x_4,\ x_2+x_3+x_4,\
                 1+x_1+x_3+x_4,\ 1+x_1),\notag\\
 \mathcal R(x)&=(x_2+x_3+x_4,\ 1+x_4,\
                 x_1+x_2+x_4,\ 1+x_2),\notag\\
 \mathcal A(x)&=(x_3,\ x_1+x_2+x_3,\ x_1,\ x_1+x_3+x_4).
 \label{eq:Z8-actions}
\end{align}
In particular, the reductions needed in the proof are
\[
\begin{array}{c|c|c}
 \text{pattern}&\text{operation}&\text{result}\\ \hline
 (0,1,0,0)&\mathrm{id}&(0,1,0,0)\\
 (0,0,1,0)&\mathrm{id}&(0,0,1,0)\\
 (1,0,1,0)&\mathcal R\circ\mathcal L&(0,1,0,0)\\
 (1,1,1,0)&\mathcal R&(0,1,0,0)\\
 (1,1,0,1)&\mathcal A&(0,0,1,0)\\
 (1,1,1,1)&\mathcal L&(0,1,0,0).
\end{array}
\]
Every operation preserves division.  Substituting the two resulting patterns
into the linear equations yields \eqref{eq:Z8-form-I} and
\eqref{eq:Z8-form-II}, with
\[
 (\alpha,\beta,\gamma,\delta,\varepsilon,\phi,\eta)
 =((-1)^{u_7},(-1)^{u_9},(-1)^{u_{11}},(-1)^{u_{12}},
   (-1)^{u_{15}},(-1)^{u_{16}},(-1)^{u_{17}}).
\]

\subsection*{Reproducible symbolic verification}

The ancillary file \texttt{z8\_structural\_verify.py} checks the linear
reduction, the eight pairs, the affine actions, both displayed normal forms,
and the eight determinant identities.  It requires Python~3.10 or later
and uses no external packages.  The determinant calculation is symbolic
in the ring
\[
 \frac{\Z[t,\alpha,\beta,\gamma,\delta,\varepsilon,\phi,\eta]}
 {(t^4-2,\alpha^2-1,\beta^2-1,\gamma^2-1,\delta^2-1,
    \varepsilon^2-1,\phi^2-1,\eta^2-1)}.
\]
It expands determinants by successive subsets of columns and collects
monomials using integer arithmetic.  Sign monomials are represented by
subsets of the seven symbols; their multiplication is symmetric difference.
Thus the program verifies universal polynomial identities, without
iterating over the \(2^{17}\) original tables or over the assignments to
the seven signs.  The six-pattern list is also checked directly on its
sixteen possible four-bit inputs, although its elementary derivation is
already given above.  The executed output is supplied in
\texttt{z8\_structural\_output.txt}.

For an independent check, the earlier exhaustive program
\texttt{z8\_certificate.py} and its recorded output are retained as ancillary
files.  They play no role in the two-normal-form proof.

\end{document}